\documentclass[12pt]{amsart}
\usepackage{amssymb,amsthm,enumerate, wasysym}
\usepackage{array,arydshln}
\usepackage{lscape}
\usepackage{pstricks, pst-plot, pst-node}
\usepackage{hyperref}                         
\usepackage[all]{xy}

\usepackage{longtable}                  

\usepackage{tikz}                                 
\usetikzlibrary{angles}
\usetikzlibrary{decorations.markings,calc}
\usetikzlibrary{cd}

\usepackage[textwidth=1.8cm]{todonotes}
\reversemarginpar

\input xy
\xyoption{all}

\hypersetup{pdftex,                           
bookmarks=true,
pdffitwindow=true,
colorlinks=true,
citecolor=black,
filecolor=black,
linkcolor=black,
urlcolor=blue,
hypertexnames=true}

\newcommand{\bG}{{\mathbf{G}}}      

\newcommand{\bB}{{\mathbf{B}}}
\newcommand{\bC}{{\mathbf{C}}}
\newcommand{\bL}{{\mathbf{L}}}

\newcommand{\bH}{{\mathbf{H}}}
\newcommand{\bT}{{\mathbf{T}}}
\newcommand{\bS}{{\mathbf{S}}}

\newcommand{\bZ}{{\mathbf{Z}}}
\newcommand{\bb}{{\mathbf{b}}}
\newcommand{\bc}{{\mathbf{c}}}
\newcommand{\bd}{{\mathbf{d}}}

\def\Sp{ \text{\rm Sp} }

\def\SL{ \text{\rm SL} }
\def\PSL{ \text{\rm PSL} }

\def\SU{ \text{\rm SU} }
\def\PSU{ \text{\rm PSU} }
\def\PGU{ \text{\rm PGU} }

\def\Spin{ \text{\rm Spin} }

\DeclareMathOperator{\Aut}{Aut}                  
\DeclareMathOperator{\Out}{Out}                  
\DeclareMathOperator{\Res}{Res}               

\DeclareMathOperator{\Irr}{Irr}

\DeclareMathOperator{\Capp}{Cap}

\newtheorem{thm}{Theorem}[section]
\newtheorem{lem}[thm]{Lemma}

\newtheorem{cor}[thm]{Corollary}
\newtheorem{prop}[thm]{Proposition}

\theoremstyle{theorem}

\theoremstyle{definition}

\newtheorem{hyp}[thm]{Hypothesis}

\theoremstyle{remark}

\begin{document}


\title[On the source algebra equivalence class of blocks with cyclic defect groups, IV]
{On the source algebra equivalence class of blocks with cyclic defect groups, IV}

\date{\today}

\author{
Gerhard Hiss and  Caroline Lassueur
}


\begin{abstract} 
To any cyclic $p$-block $\bB$ of a finite group with defect group $D$, 
Linckelmann associated an invariant $W( \bB )$, which is an indecomposable 
endo-permut\-ati\-on module over~$D$, and which, together with the Brauer tree
of~$\bB$, essentially determines its source algebra equivalence class.

In the present Part IV of our series of papers, we classify those
endo-permutation modules of cyclic $p$-groups, where $p$ is odd, which 
arise as $W( \bB )$ for cyclic $p$-blocks $\bB$ of quasisimple exceptional 
groups of Lie type. Examples with $W( \bB )$ non-trivial only occur for $p = 3$ 
and $p = 7$.
\end{abstract}

\thanks{The second author gratefully acknowledges financial support by 
SFB TRR 195.}

\maketitle


\pagestyle{myheadings}
\markboth{On the source algebra equivalence class of blocks with cyclic defect groups, IV}
{On the source algebra equivalence class of blocks with cyclic defect groups, IV}

\vspace{6mm}
\section{Introduction}

This is the fourth and last part of our series of papers devoted to the 
determination of a certain invariant $W( \bB )$ associated to a cyclic 
$p$-block $\bB$. As in the previous parts of our series, a $p$-block is a block
of a group algebra~$kG$, where~$G$ is a finite group and~$k$ is an algebraically 
closed field of characteristic $p$. In our study, we restrict ourselves to 
odd primes~$p$, and $p$-blocks arising from finite quasisimple groups~$G$, 
where, in this last part,~$G$ is an exceptional group of Lie type. For more 
notation refer to the glossary given in \cite[Section~$5$]{HL26}.

\subsection{The groups}
\label{TheGroups}
Let us begin by explicitly introducing the objects of study in this article.
Let~$r$ be a prime and let~$q$ be a power of~$r$. Let $\mathbb{F} := 
\bar{\mathbb{F}}_r$ denote an algebraic closure of the finite 
field~$\mathbb{F}_r$ with~$r$ elements.

Assume that $\bG = \Spin_8( \mathbb{F} )$ or that~$\mathbf{G}$ is one of the 
following simple exceptional groups: $G_2( \mathbb{F} )$, $F_4( \mathbb{F} )$, 
$E_6( \mathbb{F} )_{\rm sc}$, $E_7( \mathbb{F} )_{\rm sc}$ or 
$E_8( \mathbb{F} )$. Let~$F$ be a Steinberg morphism of~$\mathbf{G}$ such that 
$G = \mathbf{G}^F$ is one of 
\begin{enumerate}
\item ${^3\!D}_4(q)$; 
\item $G_2(q)$ with $q > 4$;
\item $F_4( q )$ with $q > 2$;
\item ${^2\!F}_4( q )$ with $q = 2^{2f+1} > 2$; 
\item $E_6(q)_{\rm sc}$; 
\item ${^2\!E}_6(q)_{\rm sc}$ with $q > 2$; 
\item $E_7(q)_{\rm sc}$;
\item $E_8(q)$.
\end{enumerate}
In~\cite[Section~$6$]{HL24} we proved that $W( \bB ) \cong k$, if~$p$ is the 
defining characteristic of~$G$ or if $G/Z(G)$ has an exceptional Schur 
multiplier. We thus exclude the groups $G_2(3)$, $G_2(4)$, $F_4(2)$ and
${^2\!E}_6(2)_{\rm sc}$, as these have an exceptional Schur multiplier. 
In particular, the listed groups are the universal covering groups of their 
simple quotients. From now on, assume that~$p$ is odd and $p \neq r$.

Let $\varepsilon \in \{ -1, 1 \}$. We extend the $\varepsilon$-convention for
the linear and unitary groups, as introduced in \cite[Subsection~$3.5$]{HL25},
to the groups of type~$E_6$. Thus $E_6^\varepsilon(q)_{\text{sc}}$ denotes the
group $E_6(q)_{\text{sc}}$ if $\varepsilon = 1$, respectively
${^2\!E}_6(q)_{\text{sc}}$, if $\varepsilon = -1$.

The quasisimple group~$G$ as above has a non-trivial center, if and
only if $G = E_6^{\varepsilon}(q)_{\rm sc}$ and $3 \mid q - \varepsilon$, or 
$G = E_7(q)_{\rm sc}$ and~$q$ is odd. In the latter case $|Z( G )| = 2$, and in
the first two cases, $|Z( G )| = 3$. 

We also choose a pair $(\bG^*,F)$ dual to $(\bG,F)$.

\subsection{The main results}
\label{TheMainResults}
Recall that $p$ is an odd prime with $p \neq r$, and that~$k$ denotes an 
algebraically closed field of characteristic~$p$. We can now formulate our main 
results. For the notion of regular blocks see 
{\rm \cite[Definition~$2.5.14$]{HL25}}.

\addtocounter{thm}{2}
\begin{thm}
\label{MainTheoremA}
Let~$G$ be one of the groups introduced in {\rm Subsection~\ref{TheGroups}} and 
let~$\bB$ denote a $p$-block of~$G$ with a non-trivial cyclic defect group~$D$. 
If $W( \bB ) \not\cong k$ then $p \in \{3, 7 \}$ and~$\bB$ is 
nilpotent. Moreover, $p \mid q + 1$, and we define the positive integer~$a$
by the condition that $p^a$ is the highest power of~$p$ dividing $q + 1$.

Suppose that $p \in \{3, 7 \}$ and let $s \in G^*$ be a semisimple $p'$-element 
such that $\Irr( \bB ) \subseteq \mathcal{E}_p( G, s )$. Then 
$W( \bB ) \not\cong k$ exactly in the following cases.

{\rm (a)} The block~$\bB$ is regular, i.e.\ $C^{\circ}_{\bG^*}( s ) = \bT^*$ for
some $F$-stable maximal torus $\bT^*$ of $\bG^*$, and the examples arising are 
listed in {\rm Table~\ref{ResultsI}}, where~$\bT$ denotes an $F$-stable maximal 
torus of~$\bG$ dual to~$\bT^*$. In the last two rows of this table, $p = 7$, 
whereas $p = 3$ otherwise. In fact,~$\bB$ is strictly regular, i.e.\ 
$C_{G^*}( s ) = T^*$, except for some instances in {\rm Case~VII}.$3^-$ when~$q$ 
is odd and $|C_{G^*}( s )/T^*|  = 2$.

{\rm (b)} The block~$\bB$ is not regular. Then $p = 3$, $G = E_8(q)$ and 
$C_{\bG^*}( s )$ is the regular subgroup of~$\bG^*$ with 
$C_{G^*}( s ) \cong \SL_3(q) \times [\phi_1\phi_2\phi_4\phi_6]$. (The latter 
condition determines~$C_{\bG^*}( s )$ up to conjugacy in~$G^*$.)

The Jordan decomposition of characters induces a Morita equivalence 
between~$\bB$ and the block of $C_{G^*}( s )$ containing the unipotent character 
of degree $q(q+1)$. We have $|D| = 3^{a+1}$ and $W( \bB ) \cong W_D( \{ a \} )$.
\hfill{\qedsymbol}
\end{thm}

If $p \nmid |Z( G )|$, the invariants $W( \bar{\bB} )$ arising from cyclic 
blocks~$\bar{\bB}$ of $G/Z(G)$ also arise from cyclic blocks of~$G$; see 
\cite[Lemma~$4.1$]{HL24}.  Since~$p$ is odd by hypothesis, only the groups 
$G/Z(G)$ with $G = E_6^\varepsilon(q)_{\text{sc}}$ and $p = 3$ remain to be 
investigated.

\begin{thm}
\label{MainTheoremB}
Let $\varepsilon \in \{ -1, 1 \}$ and assume that $3 \mid q - \varepsilon$. Let 
$G = E_6^\varepsilon(q)_{\text{sc}}$ and put $\bar{G} := G/Z(G)$. 
Let~$\bar{\bB}$ denote a $3$-block of~$\bar{G}$ with a non-trivial cyclic defect 
group and such that $W( \bar{\bB} ) \not\cong k$. 

Let~$\bB$ denote the $3$-block of~$G$ dominating~$\bar{\bB}$ and let~$D$ denote 
a defect group of~$\bB$. Assume that~$D$ is not cyclic. Then $|D| = 27$,
$9 \nmid q - \varepsilon$ and $q \geq 4$. Moreover, 
$[C_G(D),C_G(D)] \cong \SL_2(q) \times \SL_2(q)$ and $Z( C_G( D ) ) \cong
[\phi_{1,\varepsilon}] \times [\phi_{1,\varepsilon}\phi_{3,\varepsilon}]$ (these
conditions determine~$C_G(D)$ up to conjugation in~$G$). A Brauer correspondent 
of~$\bB$ in~$C_G(D)$ is strictly regular with respect to the torus~$\bT$ with 
label $c_{\bT} = A_2 + 2A_1$ and structure 
$T \cong [\phi_1\phi_2] \times [\phi_1\phi_2\phi_{3,\varepsilon}]$. Finally,
$W( \bar{\bB} ) = W_{\bar{D}}( \{ 1 \} )$.
\hfill{\qedsymbol}
\end{thm}

It is clear that blocks with the parameters described in 
Theorems~\ref{MainTheoremA} and~\ref{MainTheoremB} do exist provided~$q$ is 
large enough, so that~$G^*$ contains semisimple $p'$-elements with the given 
centralizers.

\setlength{\extrarowheight}{0.3ex}
{\footnotesize
\begin{table}[t]
$$
\renewcommand{\arraystretch}{1.2}
\begin{array}{rccccccc}\\ \hline\hline
\text{\rm Case} & G & c_{\bT} & T & a & |D| & W( \bB ) & \text{\rm Ref.} \\ \hline\hline
\text{\rm III}.1^- & F_4( q ) & C_3 & [\phi_1\phi_2\phi_6] & \geq 1 & 3^{a+1} & 
                     W_D( \{ a \} ) & {\rm (\ref{RegularBlocksCor})} \\ 
\text{\rm III}.2^- & & B_3 & & & & & \\ 
\text{\rm V}.2^- & {^2\!E}_6(q)_{\rm sc} & A_4 + A_1 & [\phi_1\phi_2\phi_{10}] & \geq 2 & 3^a &  
                   W_D( \{ 1 \} ) & \\ 
\text{\rm VI}.1^- & E_6(q)_{\rm sc} & D_5(a_1) & [\phi_1\phi_2\phi_4\phi_6] & \geq 1 & 3^{a+1} & 
                    W_D( \{ a \} ) & \\ 
\text{\rm VII}.1^- & E_7(q)_{\rm sc} & E_7(a_3) & [\phi_2\phi_6\phi_{10}] & \geq 2 & & 
                     W_D( \{ 1, a \} ) & {\rm (\ref{CaseXSpecial})} \\ 
\text{\rm VII}.3^- & & D_5(a_1) & [\phi_1] \times [\phi_1\phi_2\phi_4\phi_6] & \geq 1 & & 
                     W_D( \{ a \} ) & {\rm (\ref{RegularBlocksCor})} \\
\text{\rm VIII}.2^- & & E_7 & [\phi_2\phi_{18}] & & & & \\ 
\text{\rm X}.1^- & E_8(q) & D_5(a_1) & [\phi_1]^2 \times [\phi_1\phi_2\phi_4\phi_6] & 
                   \geq 1 & 3^{a+1} & \\ 
 &     & D_5(a_1)+A_2 & [\phi_1\phi_2\phi_3\phi_4\phi_6] & & & & \\ 
 &     & D_7(a_2) & [\phi_1\phi_2\phi_6\phi_8] & & & & \\ 
\text{\rm X}.3^- & & E_7(a_3) & [\phi_1\phi_2\phi_6\phi_{10}] & \geq 2 & 
                   & W_D( \{ 1, a \} ) & {\rm (\ref{CaseXSpecial})} \\ 
\text{\rm X}.4^- & & E_7 & [\phi_1\phi_2\phi_{18}] & \geq 1 & & 
                     W_D( \{ a \} ) & {\rm (\ref{RegularBlocksCor})} \\ 
\text{\rm XV}.1^- & E_7(q)_{\rm sc} & E_7(a_1) & [\phi_2\phi_{14}] & \geq 1 & 7^{a+1} & 
                  \\ 
\text{\rm XVI}.1^- & E_8(q) & E_7(a_1) & [\phi_1\phi_2\phi_{14}] & \geq 1 & & &  \\ \hline\hline 
\end{array}
$$
\smallskip
\caption{\label{ResultsI} The non-trivial invariants, (strictly) regular blocks}
\end{table}
}

The proofs of Theorems~\ref{MainTheoremA} and~\ref{MainTheoremB} are given in 
Sections~\ref{Analysis} and~\ref{QuotientGroupCase}, respectively.

\addtocounter{subsection}{2}
\subsection{How to read Table~\ref{ResultsI} and further notation}
\label{HowTo}
Let $G$, $q$ and $p$ be as in Subsection~\ref{TheGroups}, and let
$\varepsilon \in \{ -1, 1 \}$. If $p \mid q^2 - 1$, we impose the condition that
$p \mid q - \varepsilon$, and define the positive integer~$a$ by the requirement 
that~$p^a$ is the highest power of~$p$ dividing $q - \varepsilon$. If $p = 3$,
we trivially have $3 \mid q^2 - 1$, since $3 \nmid q$ by hypothesis. 
We also put $\eta := \gcd( 2, q - 1)$.

Abelian groups are described as direct products of cyclic groups as follows. 
Let~$n$ be a positive integer. Then~$[n]$ denotes a cyclic group of order~$n$. 
(Occasionally, for $n = 2, 3, 5$ or~$7$, we deviate from this convention by 
omitting the square brackets, to be more consistent with the Atlas notation.) 
Also,~$[n]^j$ indicates a direct product of~$j$ copies of~$[n]$ for 
$j \in \mathbb{Z}$, $j \geq 2$. 
The symbol~$\Phi_n$ stands for the $n$th cyclotomic polynomial, 
and $\phi_n := \Phi_n(q)$. For~$n$ odd, we put 
$\phi_{n,\varepsilon} := |\Phi_n(\varepsilon q)|$. In particular, 
$\phi_{1,\varepsilon} = q - \varepsilon$, 
$\phi_{3,\varepsilon} = q^2 + \varepsilon q + 1$ and $\phi_{5,\varepsilon}
= q^4 + \varepsilon q^3 + q^2 + \varepsilon q + 1$.

The first column in Table~\ref{ResultsI} contains a label for the various cases. 
The significance of the distinct parts of this label will be explained in the 
course of the work (see also the introduction to 
Section~\ref{TableOfDefectGroupCentralizers}). The superscripts~$+$ and~$-$ 
attached to the labels correspond to $\varepsilon = 1$ and $\varepsilon = -1$, 
respectively. The second column of the table gives our name for the group~$G$, 
as introduced in Subsection~\ref{TheGroups}.

The $G$-conjugacy classes of the $F$-stable maximal tori of~$G$ are in bijection 
with the $F$-conjugacy classes of the Weyl group of~$\bG$. In 
Table~\ref{ResultsI}, these conjugacy classes are labelled by the symbols 
introduced by Carter in~\cite[Tables~$7$--$11$]{Ca72}, under the 
heading~$c_{\bT}$, and the structure of~$T$ is given under the heading~$T$. 

The column headed~$a$ describes the conditions on~$a$ necessary to have 
$W( \bB ) \not\cong k$. The entries in the columns headed~$|D|$ are clear.
The description of the invariants $W( \bB )$ follows 
\cite[Subsections $2.2$, $2.3$]{HL25}. The last column of the table gives a 
reference to the statement giving the justification for the entries in the 
corresponding row.

Finally, an entry in a column extends its value to all rows below it, until the 
occurrence of another entry in the same column.

\subsection{Outline of the proof of Theorem~\ref{MainTheoremA}}
\label{Outline}

Assume the notation of Subsection~\ref{TheGroups} and Theorem~\ref{MainTheoremA}.
In~\cite[Proposition~$6.5$(b)]{HL24} 
we claimed that we always have $W( \bB ) \cong k$ whenever $p > 5$, where 
$p = 5$ can only occur for~$G$ of type~$E_8$. This assertion does not hold in
the stated generality, and we take the opportunity to present the correct 
version here.

\addtocounter{thm}{2}
\begin{prop}
\label{QuasisimpleLieTypeNonExceptionalMultiplier}
Assume that~$G$ is one of the groups listed in {\rm Subsection~\ref{TheGroups}}, 
or that $G$ is a Suzuki or Ree group, i.e.\ $G$ is one of $G = {^2\!B}_2(q)$ 
with $q = 2^{2f+1}$ for some $f \geq 2$, $G = {^2\!F}_4(q)$ with 
$q = 2^{2f+1}$ for some $f \geq 1$, or $G = {^2G}_2(q)$ with $q = 3^{2f+1}$ 
for some $f \geq 1$.

Let~$p$ be an odd prime with $p \nmid q$, and let~$\mathbf{B}$ be a $p$-block 
of~$G$ with a non-trivial cyclic defect group~$D$ of order $p^l$. Then 
$C_G( D ) = C_G( D_i )$ and $N_G( D ) = N_G( D_i )$ for all $1 \leq i \leq l$, 
if $p > 7$ or if $G$ is a Suzuki or Ree group. The same conclusion holds for 
$p = 5, 7$, except for the instances listed in the following table:
$$
\begin{array}{ccc}\hline\hline 
G & p & \text{\rm Cond.} \rule[- 3pt]{0pt}{ 15pt} \\ \hline\hline
E_6(q)_{\rm sc} & 5 & 5 \mid q - 1 \\
{^2\!E}_6(q)_{\rm sc} & 5 & 5 \mid q + 1 \\
E_7(q)_{\rm sc} & 5 & 5 \mid q^2 - 1 \\
E_8(q) & 5 & \text{none} \\
E_7(q)_{\rm sc} & 7 & 7 \mid q^2 - 1 \\
E_8(q) & 7 & 7 \mid q^2 - 1
\rule[- 2pt]{0pt}{10pt} \\ \hline\hline
\end{array}
$$
In particular, we have $W( \bB ) \cong k$, except, possibly, for the 
pairs~$(G,p)$ of the above table.
\end{prop}
\begin{proof}
The Suzuki and Ree groups have been treated correctly in the proof of 
\cite[Proposition~$6.5$(b)]{HL24}. Let $G$ be one of the remaining groups,
and let~$d$ be the order of~$q$ modulo~$p$. 
Suppose first that condition~{\rm ($\ast$)} in 
\cite[Subsection~$2.1$]{MalleAb} is satisfied. Then the claim follows from
\cite[Lemma~$5.3$]{HL24}. If~{\rm ($\ast$)} does not hold, there is some integer 
$j \geq 1$ such that both~$\Phi_d$ and $\Phi_{p^jd}$ divide the order polynomial 
of $\bG$. The formulas in \cite[Table~$1.3$]{GeMa} show that this happens 
exactly in the cases listed in the table.

The last assertion follows then from \cite[Lemma~$3.6$(b)]{HL24}.
\end{proof}

Except for a few general results, we will assume that $p \in \{ 3, 5, 7 \}$
right from the beginning. Let~$G$,~$\bB$ and~$D$ be as in 
Theorem~\ref{MainTheoremA}, and let~$D_1$ denote the unique subgroup of~$D$ of 
order~$p$. 

Our investigations rely in an essential way on the tables on Frank L{\"u}beck's 
website~\cite{LL0}. These contain a classification of the centralizers of the 
semisimple elements of the groups in question, tables of degrees of their 
irreducible characters, a classification of their elements of order~$3$, as well 
as a classification of their maximal tori, including the structure of these as 
abelian groups. We begin by describing the possible groups $L = C_G(D_1)$ up to 
conjugacy in~$G$. We next classify the groups $H \leq L$ that can occur as 
$H = C_G(D)$. It turns out that all such groups~$H$ have maximal tori with~$D$ 
as their Sylow $p$-subgroups. All such tori of~$H$ are determined. The results 
of this classification are given in Table~\ref{AllH}. Using the methods already 
applied for the general linear and unitary groups in \cite{HL25}, we determine 
the corresponding invariants $W( \bc )$, when $\bc$ is a regular block of~$L$; see 
Proposition~\ref{RegularBlocksCor}. Recall that~$\bc$ is a Brauer correspondent 
of~$\bB$ in~$L$.  As a consequence of these results, we find that blocks~$\bB$ 
with $W( \bB ) \not\cong k$ can only arise for $p = 3$. 

However, not all blocks of~$L$ with cyclic defect groups are regular. We 
classify all of the non-regular blocks~$\bc$ and determine their invariants
$W( \bc )$; see Corollary~\ref{NonRegularBlocksCor}.

\section{Preliminaries}
In this section $p$ is an arbitrary prime. 

\subsection{Groups with a non-trivial central $p$-subgroup}
The configurations considered in the following lemma are basic to our further
investigation. 

\addtocounter{thm}{1}
\begin{lem}
\label{CentralProducts}
Let~$G$ be a finite group with $p \mid |Z(G)|$ and let~$\bB$ be a $p$-block 
of~$G$ with a non-trivial cyclic defect group~$D$ of order~$p^l$. Write~$D_1$ 
for the unique subgroup of~$D$ of order~$p$. Then the following statements hold.

{\rm (a)} We have $N_G( D ) = N_G( C_G( D ) )$ and $N_G( D )/C_G( D )$ is a 
$p$-group.

{\rm (b)} Let $H \unlhd G$ with $[G\colon\!H] = p$ and let~$\bB_0$ denote a 
$p$-block of~$H$ covered by~$\bB$. Assume that~$D$ is chosen such that 
$D \cap H$ is a defect group of~$\bB_0$.
Then the following statements are equivalent.
\begin{itemize}
\item[{\rm (i)}] We have $D \cap H \lneq D$.
\item[{\rm (ii)}] The block $\bB_0$ is $G$-invariant.
\item[{\rm (iii)}] Every $\chi \in \Irr( \bB )$ restricts to an irreducible
character of~$\bB_0$.
\item[{\rm (iv)}] Some $\chi \in \Irr( \bB )$ restricts to an irreducible
character of~$\bB_0$.
\item[{\rm (v)}] Some $\psi \in \Irr( \bB_0 )$ is $G$-invariant.
\item[{\rm (vi)}] Every $\psi \in \Irr( \bB_0 )$ is $G$-invariant.
\end{itemize}
{\rm (c)} Assume the hypothesis of~{\rm (b)} and also that~$p$ is odd. 
Let~$\chi$ denote the unique 
non-ex\-cept\-ion\-al character of~$\Irr(\bB)$, and let~$t$ denote a generator 
of~$D$. Then the following statements hold.

If $D \cap H = D$, then 
$W( \bB_0 ) = W( \bB )$. If $D \cap H = \{ 1 \}$, then $W( \bB ) \cong k$.

Suppose that $\{ 1 \} \neq D \cap H \lneq D$, so that, in particular, 
$|D \cap H| = p^{l-1}$. 
If $l \geq 2$ and 
$W( \bB_0 ) = W_{D\cap H}( A )$ for some $A \subseteq \{ 0 , \ldots , l - 2 \}$, 
then $W( \bB ) = W_D( A )$ or $W( \bB ) = W_D( A \cup \{ l - 1 \} )$. The
former case occurs if and only if $\sigma_{\chi}( t ) = \sigma_{\chi}( t^p )$.
(For the notation~$\sigma_{\chi}$ see \cite[Definition~$2.2.1$]{HL25}.)

{\rm (d)} Suppose that $G = G_1 G_2$ with $G_1, G_2 \unlhd G$ and
$[G_1,G_2] = \{ 1 \}$. Then there exists $i_0 \in \{1,2\}$, such that 
$D \leq G_{i_0}$, and there is a block~$\bB_{i_0}$ of~$G_{i_0}$ with defect 
group~$D$, covered by~$\bB$ and such that $W( \bB ) = W( \bB_{i_0} )$.
\end{lem}
\begin{proof}
(a) The first statement is \cite[Lemma~$2.1$]{HL24}. As~$G$ acts trivially 
on~$D_1$, the group $N_G( D )/C_G( D )$ embeds into a $p$-subgroup of $\Aut(D)$. 
This gives the second statement.

(b) By our assumption on $G$ and $H$, the blocks~$\bB$ and $\bB_0$ are 
nilpotent, and we have $|\Irr( \bB )| = |D|$ and $|\Irr( \bB_0 )| = |D \cap H|$.

Suppose that $D \cap H \lneq D$. Then~$\bB_0$ is $G$-invariant, as the 
stabilizer of~$\bB_0$ contains a defect group of~$\bB$; see, e.g.\ 
\cite[Theorem~$1$(3), Section~$15$]{AlperinBook}. Now suppose that~$\bB_0$ is
$G$-invariant, let $\chi \in \Irr( \bB )$ and let~$\psi$ be an irreducible 
constituent of $\Res_H^G( \chi )$. Then $\psi \in \Irr( \bB_0 )$. Suppose that
$\Res_H^G( \chi ) \neq \psi$. Then $\chi(1)_p = p \psi( 1 )_p$ and thus 
$D \cap H = D$, since~$\chi$ and~$\psi$ have height~$0$. But then every
$\chi \in \Irr( \bB )$ has a reducible restriction to~$H$ and thus
$|D| = |\Irr( \bB_0 )| = p|\Irr( \bB )| = p|D|$, a contradiction. Thus (iii)
holds. The implications from (iii) to (iv) and from (iv) to (v) are trivial.
Now suppose that (v) holds, and let $\chi \in \Irr( \bB )$ such that
$\psi := \Res_H^G( \chi ) \in \Irr( \bB_0 )$ is irreducible. Then 
$\chi( 1 )_p = \psi( 1 )_p$ and thus $D \cap H \lneq D$. This implies (vi),
once more by the height~$0$ argument. This completes the proof of~(b).

(c) The first statement follows from \cite[Corollary~$4.4$]{HL24}. If
$D \cap H = \{ 1 \}$, then $G = D \times H$ as $\{ 1 \} \lneq O_p(Z(G)) \leq D$
and $[G\colon\!H] = p$. Thus $D = D_1$ and hence $W( \bB ) \cong k$ in this 
case; see \cite[Lemma~$3.6$(b)]{HL24}. Suppose now that 
$\{ 1 \} \lneq D \cap H \lneq D$. Then~$\bB_0$ is $G$-invariant and~$\chi$ 
restricts to an irreducible character in $\Irr( \bB_0 )$ by~(b). To proceed,
suppose that $l \geq 2$. By \cite[Lemma~$4.3$]{HL24}, we have 
$W( \bB_0 ) = \Capp(\Res_{D \cap H}( W( \bB ) ) )$. The first claim on~$W(\bB)$ 
then follows from the calculations in \cite[Subsection~$4.5$]{HL20}, and the 
second claim from \cite[Remark~$2.3.3$]{HL25}.

(d) For $i = 1, 2$, let~$\bB_i$ denote a $p$-block of~$G_i$ covered by~$\bB$. 
By \cite[Proposition~$1.5$]{Du04}, we have $D = (D \cap G_1)(D \cap G_2)$ and 
$D \cap G_i$ is a defect group of $\bB_i$ for $i = 1, 2$. As~$D$ is cyclic,
we must have $D \leq G_{i_0}$ for some ${i_0} \in \{ 1, 2 \}$. The claim that 
$W(\bB) \cong W( \bB_{i_0} )$ follows from \cite[Corollary~$4.4$]{HL24}.
\end{proof}

\addtocounter{subsection}{1}
\subsection{Unipotent characters}
\label{UnipotentCharacters}
Here $G = \bG^F$ is a finite reductive group as introduced in 
\cite[Subsection~$2.5$]{HL25}. By \cite[Proposition $2.2.20$]{GeMa}, 
a uni\-potent character~$\lambda$ of~$G$ has $Z(G)$ in its kernel, and
we also call~$\lambda$, viewed as a character of~$G/Z(G)$, a unipotent
character of~$G/Z(G)$. Let $\pi_{\rm sc} \colon \bG_{\rm sc} \rightarrow \bG$
be a simply connected covering of the derived group of~$\bG$ as in
\cite[p.~$62$]{GeMa}. By \cite[Remark~$1.5.13$(b)]{GeMa}, we have
$\pi_{\rm sc}( \bG_{\rm sc}^F ) = 
\langle u \in G \mid u \text{\rm\ unipotent} \rangle$. Thus there is a degree 
preserving bijection between the unipotent characters of $\bG_{\rm sc}^F$ and 
those of~$G$; see \cite[Lemma~$2.3.14$]{GeMa}. Now 
$\bG_{\rm sc}^F \cong H_1 \times \cdots \times H_m$ with $H_i := \bH_i^{F_i}$, 
where $\bH_i$ is a simple direct factor of $\bG_{\rm sc}$ and $F_i$ is a 
suitable power of~$F$; see \cite[Corollary~$1.5.16$]{GeMa}. Moreover, the 
groups $\bH_i$ are of simply connected type for $1 \leq i \leq m$; see 
\cite[Proposition~$1.5.10$]{GeMa}. As unipotent characters distribute over 
direct products, the degree of a unipotent character of~$G$ is a product of 
degrees of unipotent characters of the~$H_i/Z(H_i)$. 

Recall that $H_i/Z(H_i)$ is almost simple or solvable; see 
\cite[Theorems~$2.2.6$(c) and~$2.2.7$(a)]{Gor}. The latter 
only occurs in four cases, when $H_i/Z(H_i)$ is isomorphic to one of 
$\SL_2( 2 ), \SL_2( 3 ), \SU_3( 2 )$ or ${^2\!B}_2(2)$. In these cases, the 
degrees of the unipotent characters are powers of~$2$, except for $\SL_2(3)$, 
where the degrees are~$1$ and~$3$. If ~$H_i/Z(H_i)$ is non-solvable, its unique 
non-abelian simple normal subgroup is a composition factor of~$G$, and every 
non-abelian composition factor of~$G$ arises in this way. If~$H_i/Z(H_i)$ is 
non-solvable and not simple, it is isomorphic to one of the following four 
groups: $\Sp_4( 2 )$, $G_2(2)$, ${^2\!F}_4(2)$ or ${^2G}_2(3)$.

\addtocounter{thm}{1}
\begin{lem}
\label{YetToBeProved}
Suppose that~$p$ is odd and different from~$3$, if the defining characteristic 
of~$\bG$ equals~$3$. In the above setting, assume that for every 
$1 \leq i \leq m$, either~$H_i/Z(H_i)$ is solvable or simple. Let~$\lambda$ be 
a unipotent character of~$G$.

If~$G$ is solvable, $\lambda(1)_p = 1$. If~$G$ is non-solvable, let~$S$ be a 
non-abelian composition factor of~$G$. Then
$$\frac{|G|_p}{\lambda(1)_p} \geq |Z(G)|_p\frac{|S|_p}{M_{S,p}},$$
where
\begin{equation}
\label{DefineMSp}
M_{S,p} := 
\max\{ \mu(1)_p \mid \mu \in \Irr(S), \mu \text{\rm\ unipotent} \}.
\end{equation}
\end{lem}
\begin{proof}
For each $1 \leq i \leq m$ let $\lambda_i$ be a unipotent character of~$H_i$ 
such that $\lambda( 1 ) = \prod_{i=1}^m \lambda_i(1)$. Since~$p$ is odd and 
unequal to~$3$ if~$3$ is the defining characteristic of~$\bG$, our preliminary 
remarks show that $\lambda_i(1)_p = 1$ if~$H_i$ is solvable. If~$G$ is solvable, 
so are the $H_i$ for $1 \leq i \leq m$, giving our first claim.

Suppose then that~$G$ is non-solvable. Choose the notation such that 
$H_1, \ldots , H_{m'}$ are exactly the non-solvable groups among the~$H_i$, 
$1 \leq i \leq m$, and that $S \cong H_1/Z( H_1 )$. Let $S_i = H_i/Z(H_i)$ for 
$1 \leq i \leq m'$. Since $Z( H_i )$ is in the kernel of $\lambda_i$, we have
$\lambda_i( 1 ) \mid |S_i|$ for $1 \leq i \leq m'$. Hence
$$\frac{|G|_p}{\lambda(1)_p} \geq 
|Z(G)|_p \prod_{i = 1}^{m'} \frac{|S_i|_p}{\lambda_i(1)_p} \geq 
|Z(G)|_p\frac{|S_1|_p}{\lambda_1(1)_p} \geq |Z(G)|_p \frac{|S|_p}{M_{S,p}}$$
as claimed.
\end{proof}

We say that~$\bG$ is a group of type~$A$, if every simple component 
of~$[\bG,\bG]$ has type~$A$. In this case, the groups $H_i$ exhibited 
above are of the form $\SL_{n_i}( q_i )$ and $\SU_{n_i'}( q_i' )$ for integers 
$n_i, n_i' \geq 2$ and powers $q_i, q_i'$ of the defining characteristic 
of~$\bG$. The information collected in the following lemmas on groups of 
type~$A$ will be used later on.

\begin{lem}
\label{SolvableCentralQuotient}
Suppose that~$\bG$ is a group of type~$A$ with $[\bG,\bG]$ non-trivial and such
that~$G/Z(G)$ is solvable. Then~$G/Z(G)$ contains a subgroup isomorphic to one 
of~$\SL_2(2)$,~$\SU_3(2)$,~$\PSU_3(2)$ or~$\PGU_3( 2 )$. In particular, 
$3 \mid |G/Z(G)|$.
\end{lem}
\begin{proof}
Put $\bZ := Z( \bG )$ and $Z^{\circ} := {\bZ^{\circ}}^F$. Then $G/Z \cong
(G/Z^{\circ})/(Z/Z^{\circ})$. In particular,~$G/Z^{\circ}$ is solvable.
Notice that $G/Z^{\circ} \cong (\bG/\bZ^{\circ})^F$.

Now $\bG/\bZ^{\circ}$ is semisimple, and thus $\bG/\bZ^{\circ} = 
\bH_1\cdots\bH_m$, where the $\bH_i$ are the closed normal simple subgroups
of~$\bG/\bZ^{\circ}$; see \cite[$1.1.13$]{GeMa}. The Steinberg morphism~$F$
permutes the factors~$\bH_i$; see \cite[$1.5.14$]{GeMa}. We claim that~$F$
fixes each of these factors. Otherwise, $((\bG/\bZ^{\circ})_{\rm sc})^F$ would
have a non-abelian composition factor by \cite[Corollary~$1.5.16$]{GeMa}.
However, by~\cite[Proposition~$1.4.13$]{GeMa}, the group
$((\bG/\bZ^{\circ})_{\rm sc})^F$ is solvable, if and only if 
$(\bG/\bZ^{\circ})^F$ is. This proves our claim.

It follows that $H_1 \cdots H_m$ is a subgroup of $(\bG/\bZ^{\circ})^F$ and
hence solvable. As the groups~$\bH_i$ are simple of type~$A$ and~$H_i$ is 
solvable for $1 \leq i \leq m$, each~$H_i$ is isomorphic to one 
of~$\SL_2(2)$,~$\SU_3(2)$ or~$\PGU_3( 2 )$. Since $Z/Z^{\circ}$ is in the 
center of $G/Z^{\circ} \cong (\bG/\bZ^{\circ})^F$, the subgroup~$H_i$ of 
$(\bG/\bZ^{\circ})^F$ yields an embedding of $H_i/Z_i$ with 
$Z_i \leq Z( H_i )$ into $G/Z \cong (G/Z^{\circ})/(Z/Z^{\circ})$. Now~$\SU_3(2)$ 
has a center of order~$3$, whereas the other two groups have trivial center. 
This proves our assertion.
\end{proof}

We next examine unipotent character degrees for specific finite simple groups, 
which occur as composition factors of some relevant centralizers of semisimple 
elements. The degrees considered in the next three lemmas can be determined with 
the formulas given in \cite[Subsection~$13.8$]{C2}, and with the tables in
\cite[Subsection~$13.9$]{C2}. Lemma~\ref{TypeBAndD} is based on computations
by Frank L{\"u}beck.

\begin{lem}
\label{SLSUp5}
Let $p \in \{5, 7 \}$, let~$S$ be one of the groups $\PSL_j( q )$ or 
$\PSU_j( q )$ for $2 \leq j \leq 4$ with $p \mid q^2 - 1$, and let $\lambda$ be 
a unipotent character of~$S$. Then $p \nmid \lambda( 1 )$.
\hfill{\qedsymbol}
\end{lem}

For the next two lemmas, let $p = 3$ and let~$q$ be a prime power with 
$3 \mid q^2 - 1$. Let~$\varepsilon$ be defined as in 
{\rm Subsection~\ref{HowTo}} and write~$3^a$ for the highest power of~$3$ 
dividing $q - \varepsilon$. We also write $\nu_3( m ) := \log_3( m_3 )$ for the
$3$-logarithm of the $3$-part $m_3$ of an integer~$m$.

\begin{lem}
\label{SLSUp3}
Adopt the $\varepsilon$-convention for the linear and unitary groups as in 
{\rm \cite[Subsection~$3.5$]{HL25}}.

{\rm (a)} Let~$S$ be one of the groups $\PSL^{\varepsilon}_j( q )$ for 
$j \in \{ 2, 3, 4, 5, 6, 8 \}$ or $\PSL^{-\varepsilon}_j( q )$ for 
$3 \leq j \leq 6$. 
Then the invariants $|S|_3$ and $M_{S,3}$ are as given in the following tables.
\setlength{\extrarowheight}{0.3ex} 
$$
\begin{array}{c|cccccc} \hline\hline
\renewcommand{\arraystretch}{1.2}
S & \PSL^{\varepsilon}_2( q ) & \PSL^{\varepsilon}_3( q ) & 
    \PSL^{\varepsilon}_4( q ) & \PSL^{\varepsilon}_5( q ) & 
    \PSL^{\varepsilon}_6( q ) & 
    \PSL^{\varepsilon}_8( q ) \\ 
\nu_3(|S|) & a & {2a} & {3a+1} & {4a + 1} & {5a+1} & {7a + 2} \\ 
\nu_3(M_{S,3}) & 0 & 0 & 1 & 1 & 2 & 2 \\ \hline\hline
\end{array}
$$

\setlength{\extrarowheight}{0.3ex}
$$
\begin{array}{c|cccc} \hline\hline
\renewcommand{\arraystretch}{1.2}
S & \PSL^{-\varepsilon}_3( q ) & 
    \PSL^{-\varepsilon}_4( q ) & \PSL^{-\varepsilon}_5( q ) & 
    \PSL^{-\varepsilon}_6( q ) \\ 
\nu_3(|S|) & {a} & {2a} & {2a} & {3a+1} \\ 
\nu_3(M_{S,3}) & a & 0 & a & 3a + 1 \\ \hline\hline
\end{array}
$$

\medskip
{\rm (b)} We will also need the corresponding information for some of these 
groups defined over extension fields.

$$
\begin{array}{c|cc|cc} \hline\hline
\renewcommand{\arraystretch}{1.2}
 & \multicolumn{2}{c}{ \varepsilon = 1} & \multicolumn{2}{|c}{\varepsilon = -1} \\
S & \nu_3(|S|) & \nu_3(M_{S,3}) & \nu_3(|S|) & \nu_3(M_{S,3}) \\ \hline
\PSL_2(q^2)    & a     & 0     & a      & 0 \\ 
\PSL_2(q^3 )   & {a+1} & 0     & {a+1}  & 0 \\ 
\PSL_2(q^4)    & a     & 0     & a      & 0 \\ 
\PSL_3(q^2)    & {3a}  & 0     & {3a+1} & 0  \\ 
\PSL_3(q^3)    & {2a+2}& 0     & {a+1}  & {a+1}  \\
\PSU_3(q^3)    & {a+1} & {a+1} & {2a+2} & 0  \\
\PSU_4(q^2)    & {2a}  & 0     & {2a}   & 0 \\ \hline\hline
\end{array}
$$
\hfill{\qedsymbol}
\end{lem}

We continue with some relevant simple groups not of type~$A$. 

\begin{lem}
\label{TypeBAndD}
{\rm (a)} Here we list the invariants~$\nu_3(|S|)$ and~$\nu_3(M_{S,3})$.

\setlength{\extrarowheight}{0.3ex}
$$
\begin{array}{c|cc|cc} \hline\hline
\renewcommand{\arraystretch}{1.2}
 & \multicolumn{2}{c}{ \varepsilon = 1} & \multicolumn{2}{|c}{\varepsilon = -1} \\
S & \nu_3(|S|) & \nu_3(M_{S,3}) & \nu_3(|S|) & \nu_3(M_{S,3}) \\ \hline
\text{\rm P}\Omega^+_{10}(q) & {5a+1} & {4a+1} & {4a+1} & 1 \\
\text{\rm P}\Omega^+_{14}(q) & {7a+2} & {4a+2} & {6a+2} & 2 \\
\text{\rm P}\Omega^+_{16}(q) & {8a+2} & {4a+2} & {8a+2} & {4a+2} \\
\text{\rm P}\Omega^-_{8}(q)  & {3a+1} & 1      & {3a+1} & 1 \\
\text{\rm P}\Omega^-_{12}(q) & {5a+1} & 1      & {5a+1} & 1 
\\ \hline\hline
\end{array}
$$

\medskip
{\rm (b)} In the following cases, apart from~$\nu_3(|S|)$, we give all 
non-trivial $3$-parts of the unipotent character degrees.

\setlength{\extrarowheight}{0.3ex}
$$
\begin{array}{c|cc|cc} \hline\hline
\renewcommand{\arraystretch}{1.2}
 & \multicolumn{2}{c}{ \varepsilon = 1} & \multicolumn{2}{|c}{\varepsilon = -1} \\
S & \multicolumn{1}{c}{\nu_3(|S|)} & \multicolumn{1}{c}{\nu_3(\lambda(1))} & 
    \multicolumn{1}{|c}{\nu_3(|S|)} & \multicolumn{1}{c}{\nu_3(\lambda(1))} \\ \hline
\text{\rm P}\Omega_{7}(q)    & {3a+1} & 1, {2a+1}    & {3a+1} & 1, {2a+1} \\
\text{\rm P}\Omega_{9}(q)    & {4a+1} & 1, {2a+1}    & {4a+1} & 1, {2a+1} \\
\text{\rm P}\Omega^+_{12}(q) & {6a+2} & 1, 2, {4a+2} & {6a+2} & 1, 2, {4a+2} \\
\text{\rm P}\Omega^-_{10}(q) & {4a+1} & 1            & {5a+1} & 1, {4a+1}
\\ \hline\hline
\end{array} 
$$

\medskip
{\rm (c)} Finally, we list~$\nu_3(|S|)$ and all the $3$-parts of the unipotent 
character degrees larger than~$3^4$, in case of $E_6(q)$ those of degree larger 
than~$3^2$.

\setlength{\extrarowheight}{0.3ex}
$$
\begin{array}{c|cc|cc} \hline\hline
\renewcommand{\arraystretch}{1.2}
 & \multicolumn{2}{c}{ \varepsilon = 1} & \multicolumn{2}{|c}{\varepsilon = -1} \\
S & \multicolumn{1}{c}{\nu_3(|S|)} & \multicolumn{1}{c}{\nu_3(\lambda(1))} & 
    \multicolumn{1}{|c}{\nu_3(|S|)} & \multicolumn{1}{c}{\nu_3(\lambda(1))} \\ \hline
E_6(q)       & {6a+4} & 3, {4a+2}, {6a-1} & {4a+2} & {3a+2}, {4a-1} \\
E_7(q)       & {7a+4} & \begin{array}{ll} {4a+3}, {4a+4} \\ {6a-1}, {7a+4} \end{array} 
             & {7a+4} & \begin{array}{ll} {4a+3}, {4a+4} \\ {6a-1}, {7a+4} \end{array} \\
{^2\!E}_6(q) & {4a+2} & {3a+2}, {4a-1} & {6a+4} & 3, {4a+3}, {6a-1} \\
{^3\!D}_4(q) & {2a+2} & {2a}, {2a+2} & {2a+2} & {2a}, {2a+2} \\ \hline\hline 
\end{array} 
$$
\hfill{\qedsymbol}
\end{lem}

\addtocounter{subsection}{5}
\subsection{Miscellaneous results on block theory}
\label{SomeRepresentationTheory}
We continue with the notation of \cite[Subsection~$2.5$]{HL25}. In particular,
$G^* = {\bG^*}^F$ is a finite reductive group dual to~$G$. We assume that 
$p \neq r$, where~$r$ denotes the defining characteristic of~$\bG$.
We will make use of Lusztig's generalized Jordan decomposition of characters; 
see \cite{Lu} and \cite[Theorem~$11.5.1$]{DiMi2}, where we adopt the definition 
of unipotent characters for disconnected groups from \cite[p.~$183$]{DiMi2}.

\addtocounter{thm}{1}
\begin{lem}
\label{LemmaOnBroueMichelI}
Let~$\bB$ be a $p$-block of~$G$ with defect group~$D$. Let $s \in G^*$ be 
semisimple such that there exists 
$\chi \in \Irr( \bB ) \cap \mathcal{E}_p( G, s )$. 
Let~$\lambda'$ be a unipotent character of~$C_{G^*}(s)$ which corresponds 
to~$\chi$ via Lusztig's generalized Jordan decomposition of characters, and 
let~$\lambda$ denote a constituent of the restriction of~$\lambda'$ 
to~$C^{\circ}_{G^*}(s)$. 

Suppose that~$s$ is a $p'$-element or that 
$p \nmid |Z( \bG )/Z^{\circ}( \bG )|$. Then
$|C^{\circ}_{G^*}(s)|_p = |C_{G^*}(s)|_p$ and $\lambda(1)_p = \lambda'(1)_p$.
Moreover,
$$|D|\lambda(1)_p = |C^{\circ}_{G^*}(s)|_p$$
if~$\chi$ is of height~$0$.
\end{lem}
\begin{proof}
By the hypothesis on~$s$, respectively~$p$, and the results reported 
in~\cite[\S $2.5.1$]{HL25}, the order of $C_{G^*}( s )/C^{\circ}_{G^*}( s )$ is 
prime to~$p$. This proves the first two statements.

We have
\begin{equation}
\label{DegreeChi}
\chi(1) = [G^*\colon\!C_{G^*}(s)]\lambda'(1);
\end{equation}
see \cite[Proposition~$11.5.6$]{DiMi2}. Now $|D|\chi(1)_p = |G|_p$, as~$\chi$
has height~$0$. Since $|G| = |G^*|$ by \cite[Proposition~$4.4.4$]{C2}, this
implies our third claim. 
\end{proof}

\begin{cor}
\label{CentralDefectCor}
Let the notation and hypotheses be as in {\rm Lemma \ref{LemmaOnBroueMichelI}}.
Assume in addition that $D \leq Z(G)$. If $\lambda(1)_p = 1$, then there is an 
$F$-stable maximal torus~$\bT$ of~$\bG$ such that~$D$ is a Sylow $p$-subgroup 
of~$T$.
\end{cor}
\begin{proof}
We have $|C^{\circ}_{G^*}(s)|_p = |D|$ by Lemma~\ref{LemmaOnBroueMichelI}.
Let~$\bT$ and~$\bT^*$ be a dual pair of $F$-stable maximal tori such that
$\bT \leq \bG$ and $\bT^* \leq C^{\circ}_{\bG^*}(s)$. As $|T^*| = |T|$
by \cite[Corollary~$4.4.2$]{C2}, and $D = O_p(Z(G)) \leq T$, we have
$|D| \leq |T^*|_p \leq |C^{\circ}_{G^*}( s )|_p = |D|$. This gives our result.
\end{proof}

\begin{lem}
\label{LemmaOnBroueMichelII}
Let~$\bB$ be a $p$-block of~$G$ with defect group~$D$. Let $s \in G^*$ denote a
semisimple $p'$-element such that $\Irr( \bB ) \subseteq \mathcal{E}_p( G, s )$.

Let $t \in Z(D)$ and assume that $\bH := C_{\bG}( t )$ is a regular subgroup 
of~$\bG$. Let~$\bc$ be a Brauer correspondent of~$\bB$ in $H = C_G( t )$.
Choose a regular subgroup $\bH^*$ of~$\bG^*$ dual to~$\bH$.
Then there is $s' \in H^*$, conjugate to~$s$ in $G^*$, such that $\Irr( \bc )
\subseteq \mathcal{E}_p( H, s' )$.
\end{lem}
\begin{proof}
This follows from~\cite[Th{\'e}or{\`e}me~$3.2$]{BrouMi}. 
\end{proof}

In the situation of the above lemma, we may thus assume that $s = s'$.
We will also need the following result on regular blocks.
\begin{lem}
\label{RegularBlocksLem}
Let the notation and hypotheses be as in {\rm Lemma~\ref{LemmaOnBroueMichelII}}
(with $s' = s$).

{\rm (a)} If~$\bB$ is a regular, respectively strictly regular block, then so 
is~$\bc$.

{\rm (b)} Assume in addition that $N_G( H )/H$ is a $p$-group. If 
$|A_{\bH^*}(s)^F| < p$ and~$\bc$ is regular, then so is~$\bB$. If~$\bc$ 
is strictly regular, so is~$\bB$.
\end{lem}
\begin{proof}
Suppose that~$\bB$ or~$\bc$ is regular with respect to a torus $\bT$. 
Then, without loss of generality,~$D$ is a Sylow $p$-subgroup of~$T$ by 
\cite[Lemma~$2.5.16$]{HL25}. In particular, $\bT \leq C_{\bG}( D ) = \bH$.
Moreover, there is an $F$-stable maximal torus $\bT^* \leq \bH^*$, dual
to~$\bH$,  with $s \in T^*$.

(a) If~$\bB$ is regular, we have $C^{\circ}_{\bG^*}( s ) = \bT^*$ by
definition. Then $C^{\circ}_{\bH^*}( s ) = \bT^*$, so that~$\bc$ is regular. 
If~$\bB$ is strictly regular, then $C_{G^*}( s ) = T^*$, hence 
$C_{H^*}( s ) = T^*$, so that~$\bc$ is strictly regular.

(b) Assume that~$\bc$ is regular. Since~$D$ is a $p$-subgroup of~$T$, we have
$N_G( \bT ) \leq N_G( T ) \leq N_G( D ) \leq N_G( C_G( D ) ) = 
N_G( H )$. 

Choose $\theta \in \Irr(T)$ of $p'$-order such that the pairs $(\bT^*,s)$ and
$(\bT,\theta)$ are in duality. Let $x \in N_G( \bT )$ stabilize~$\theta$. 
Then 
$$\varepsilon_{\bH}\varepsilon_{\bT}R_{\bT}^{\bH}(\theta) =
\varepsilon_{\bH}\varepsilon_{\bT}R_{\bT}^{\bH}({^x\!\theta})
= {^x\!(\varepsilon_{\bH}\varepsilon_{\bT}R_{\bT}^{\bH}(\theta))};$$
for the latter equality see \cite[Proposition~$11.3.10$]{DiMi2}. In 
particular,~$x$ permutes the irreducible constituents of
$\varepsilon_{\bH}\varepsilon_{\bT}R_{\bT}^{\bH}(\theta)$. By hypothesis, we
have $C^{\circ}_{\bH^*}( s ) = \bT^*$. By 
\cite[Lemmas~$2.5.15$,~$2.5.16$]{HL25}, the number of constituents of 
$\varepsilon_{\bH}\varepsilon_{\bT}R_{\bT}^{\bH}(\theta)$
equals $|A_{\bH^*}(s)^F|$. Moreover, there is one such constituent,~$\psi$ say,
with $\psi \in \Irr( \bc )$. 

As~$\theta$ is of $p'$-order,~$D$ is in the kernel of~$\psi$, so that~$\psi$ is 
the canonical character 
of~$\bc$. Let~$l$ be the smallest positive integer such that~$x^l$ fixes~$\psi$. 
Then~$x^l$ fixes~$\bc$. By hypothesis, $N_G(H)/H$ is a $p$-group. Brauer's 
extended first main theorem implies that~$H$ is the stabilizer of~$\bc$ 
in~$N_G( H )$, and thus $x^l \in H$. Now $l \leq |A_{\bH^*}(s)^F| < p$ by
hypothesis, which implies that $x \in H$.
It follows that 
\begin{equation}
\label{Eq13}
N_G( \bT, \theta )/T = N_H( \bT, \theta )/T. 
\end{equation}
The right hand side of~(\ref{Eq13}) is isomorphic to $A_{\bH^*}(s)^F$ by 
\cite[Lemma $2.5.16$]{HL25}. 

Put $W( s ) := N_{C_{\bG^*}(s)}( \bT^* )/\bT^*$. The Weyl group of 
$C^{\circ}_{\bG^*}(s)$ with respect to~$\bT^*$ is isomorphic to an $F$-stable 
normal subgroup~$W^{\circ}(s)$ of~$W(s)$, and $W( s )/W^{\circ}( s ) 
\cong A_{\bG^*}( s )$; see~\cite[Remark~$3.5.2$]{DiMi2}. By duality, 
$W(s)^F = (N_{C_{\bG^*}(s)}(\bT^*)/\bT^*)^F$ is isomorphic to 
$N_G( \bT, \theta )/T$. Since $A_{\bH^*}(s)^F$ embeds into
$A_{\bG^*}(s)^F$, it follows from~(\ref{Eq13}) that $W^{\circ}( s )^F$ is
trivial and $A_{\bG^*}(s)^F \cong A_{\bH^*}(s)^F$. Clearly,
$W^{\circ}( s )^F = \{ 1 \}$ implies $C^{\circ}_{\bG^*}(s) = \bT^*$, which gives 
our first statement. The second follows from this and 
$A_{\bG^*}(s)^F \cong A_{\bH^*}(s)^F$.
\end{proof}

\section{The proof of Theorem~\ref{MainTheoremA}}
\label{Analysis}
Here, we return to the notation and conventions introduced in 
Subsections~\ref{TheGroups} and~\ref{HowTo}.

\subsection{Notation and outline of strategy}
Let~$(\bG,F)$ be one of the instances introduced in Subsection~\ref{TheGroups}. 
Then $G = \bG^F$ is quasisimple. In this section, we treat the case of cyclic 
blocks of~$G$. The working assumptions for this objective are collected in 
Hypothesis~\ref{NotaHypo}. These assumptions and the corresponding notation
will be kept until the end of this section.

\addtocounter{thm}{1}
\begin{hyp}
\label{NotaHypo}
{\rm 
{\ }

(a) Let $p \in \{ 3, 5, 7 \}$, where $p = 5$ only occurs for the groups of rank 
at least $6$, and $p = 7$ only for $G = E_7(q)_{\rm sc}$ or $G = E_8(q)$. Assume 
that $p \neq r$, so that $p \nmid q$.

(b) Let~$\bB$ be a $p$-block of~$G$ with a non-trivial cyclic defect group~$D$.
    Let~$D_1$ denote the unique subgroup of~$D$ of order~$p$.

(c) Assume that $C_G( D ) \lneq C_G( D_1 )$.

(d) Put $\bL := C_{\bG}( D_1 )$ and $\bH := C_{\bG}( D )$.

(e) Assume that $p \mid |Z( [\mathbf{L}, \mathbf{L}] )|$.

(f) Let~$\bc$ denote a Brauer correspondent of~$\bB$ in~$L$.
}\hfill{$\Box$}
\end{hyp}

Notice that the algebraic groups~$\bL$ and~$\bH$ introduced in 
Hypothesis~\ref{NotaHypo}(d) are connected. Indeed, as~$\bG$ is simply 
connected, centralizers of semisimple elements of~$\bG$ are connected by a 
theorem of Steinberg; see \cite[Theorem~$3.5.6$]{C2}.

Let us justify the assumptions made in Hypothesis~\ref{NotaHypo}. Our aim is to
compute the invariant~$W( \bB )$ for~$p$ odd. In \cite[Propositions~$6.3$]{HL24} 
we proved that $W( \bB ) \cong k$, if $p \mid q $. 
Proposition~\ref{QuasisimpleLieTypeNonExceptionalMultiplier} shows that we may 
assume $p \leq 7$, and restricts the groups to consider for $p \in \{ 5, 7 \}$.
If $C_G( D ) = C_G( D_1 )$, 
then $W(\mathbf{B}) \cong k$ by \cite[Lemma~$3.6$(b)]{HL24}. As~$D$ is a defect 
group of a $p$-block of~$L$, the Sylow $p$-subgroup of~$Z(L)$ is contained 
in~$D$. If $C_G( D ) \lneq C_G( D_1 )$, then $D \not\leq Z(L)$. By 
\cite[Corollary~$5.2$]{HL24}, this implies that 
$p \mid |Z( [\mathbf{L}, \mathbf{L}] )|$. 

Since $W( \bB ) = W( \bc )$, it suffices to compute~$W( \bc )$. As we are
only interested in the cases where $W( \bc ) \not\cong k$, we will infer this
latter condition whenever convenient.

In a first step, we determine the candidates, up to conjugation in~$G$, for the 
groups $L = C_G( D_1 )$. As these are centralizers of elements of order~$p$, this 
step is achieved with the help of~\cite[Tables~$4.7.3$A and~$4.7.3$B]{Gor}. The
corresponding information for $p = 3$ is also contained in \cite{LL3}. The
description of the groups~$L$ is contained in Table~\ref{D1Centralizers} below.
Three of these groups immediately lead to $W( \bc ) \cong k$, so that we neglect 
them in the following discussion. In a second step, we determine the candidates 
for the groups $H = C_G(D)$, up to conjugation in~$G$. This step crucially 
relies on~\cite{LL}, which contains a classification, up to conjugation in~$G$, 
of the centralizers of the semisimple elements of~$G$. Our task is simplified by
the criteria collected in Lemma~\ref{CriteriaForH}, which can be checked with 
the tables~\cite{LL}. This approach might lead to candidates~$C_G( D )$ 
and~$C_G( D' )$, which both lie in~$L$, and with~$D$ and~$D'$ conjugate in~$G$, 
but not in~$L$. However, an element of~$G$ conjugating~$D$ to~$D'$ normalizes 
$D_1 = (D')_1$ and hence~$L$. We thus indeed get all the candidates for the 
pairs~$(L,H)$, up to simultaneous conjugation in~$G$. Concurrently with this 
classification, we determine particular maximal tori of~$H$ which have a 
conjugate of~$D$ as Sylow $p$-subgroups. The corresponding information is, among 
many other data, collected in Table~\ref{AllH}. The structures of the maximal 
tori of~$G$, as abelian groups, are given in \cite{LL4,LL4a}. We also use the 
irreducible character degrees of some relevant groups; this information is taken 
from~\cite{LL2}. Furthermore, we employ Lusztig's generalized Jordan 
decomposition of characters in an essential way; see \cite{Lu}.

\begin{lem}
\label{CriteriaForH}
Let the notation be as in {\rm Hypothesis~\ref{NotaHypo}}.

{\rm (a)} If $\bT \leq \bH$ is an $F$-stable maximal torus, then $\bT \leq \bL$. 

{\rm (b)} The Sylow $p$-subgroup of~$Z( H )$ equals~$D$. Every $F$-stable 
maximal torus of~$\bH$ contains $F$-stable elements of order~$|D|$.

{\em (c)} Let $s \in Z( H )$. Suppose that $|D| \mid |Z( C_G( s ) )|$. Then
$C_{\bG}( s ) = \bH$.

{\rm (d)} The center of~$H$ contains exactly $p - 1$ elements of order~$p$.
If~$s$ is one of these, $C_{\bG}( s ) = \bL$.

{\rm (e)} Suppose that~$L'$ is a normal subgroup of~$L$ of index~$p$ and that
$D \not\leq L'$. If~$H$ contains a maximal torus~$T$ with a cyclic Sylow 
$p$-subgroup~$P$ and such that $L'T = L$, then $D = P$.
\end{lem}
\begin{proof}
Let us begin with a preliminary remark. As~$\bG$ is simply connected by 
hypothesis, a theorem of Steinberg implies that~$C_{\bG}( s )$ is connected for 
every semisimple element $s \in G$; see \cite[Theorem~$3.5.6$]{C2}. It follows 
that $Z( C_{\bG}( s ) )^F = Z( C_G( s ) )$ for every such element~$s$ by 
\cite[Proposition~$3.6.8$]{C2}. These results apply in particular to~$\bL$ 
and~$\bH$. 

(a) This is clear since $\bH \leq \bL$.

(b) As~$D$ is a defect group of a $p$-block of~$G$, it is a radical $p$-subgroup.
The first claim follows from \cite[Lemma~$2.1$]{HL24}. As $D \leq Z( H ) = 
Z( \bH )^F \leq Z( \bH )$, and $Z( \bH )$ is contained in every maximal torus 
of~$\bH$, the second claim follows from the first.

(c) It suffices to show that $C_{\bG}( s ) \leq \bH$. Since $D \leq \bH \leq 
C_{\bG}( s )$, we get $Z( C_{\bG}( s ) ) \leq C_{\bG} ( D ) = \bH$. Hence
$Z( C_{\bG}( s ) ) \leq Z( \bH )$. Thus $Z( C_G( s ) ) = 
Z( C_{\bG}( s ) )^F \leq Z( \bH )^F = Z( H )$. Our hypothesis and~(b) imply
that $D \leq Z( C_G( s ) ) = Z( C_{\bG}( s ) )^F \leq  Z( C_{\bG}( s ) )$.
It follows that $C_{\bG}( s ) \leq C_{\bG}( Z( C_{\bG}( s ) ) ) 
\leq C_{\bG}( D ) = \bH$.

(d) This is clear by~(b), as $D_1 \leq D \leq Z(H)$ and $\bL = C_{\bG}( D_1 )$.

(e) Let $t \in T$ be a generator of~$P$. Then every $p$-element of~$T$ is a 
power of~$t$. As $L = L'T$ and $[L\colon\!L'] = p$, there is a $p$-element 
in $T \setminus L'$. In particular, $t \not\in L'$. Since $D \leq Z(H)$, we
have $D \leq T$ and hence $D \leq P$. If $|D| < |P|$, then 
$D \leq \langle t^p \rangle \leq L'$, a contradiction. This yields our claim.
\end{proof}
 
\addtocounter{subsection}{2}
\subsection{The description of the $D_1$-centralizers}
\label{AnalysisExceptionalGroups}
Let $(\bG,F)$ be one of the instances introduced in 
Subsection~\ref{TheGroups}. Throughout this subsection, we assume
Hypothesis~\ref{NotaHypo}, in particular its notation. Recall the significance 
of the parameters~$\varepsilon$ and~$a$, and the $\varepsilon$-convention of 
Subsection~\ref{TheGroups}. We use the term inner-diagonal automorphism as
defined in~\cite[Definition~$2.5.13$]{Gor}. The notation for the groups~$L$ in 
Table~\ref{D1Centralizers} is explained in Lemma~\ref{ListOfLs}(a) and~(c) 
below.

\begin{table}
\renewcommand{\baselinestretch}{1.2}
$$
\begin{array}{ccccc}\hline\hline
\multicolumn{1}{c}{\text{\rm Case}} & G & L & p & \text{\rm Cond.} \rule[- 3pt]{0pt}{ 16pt} \\ \hline\hline
\text{\rm I} & {^3\!D}_4(q) & ([q^2 + \varepsilon q + 1] \circ_3 \SL_3^\varepsilon(q)).3 & 3 &
\text{none} \rule[-2pt]{0pt}{ 13pt} \\ \hline
\text{\rm II} & G_2( q ) & \SL_3^\varepsilon(q) & 3 & q > 4 \\ \hline
\text{\rm III} & F_4( q ) & (\SL_3^\varepsilon(q) \circ_3 \SL_3^\varepsilon( q )).3 & 3 & q > 2 \\ \hline
\text{\rm IV} & {^2\!F}_4( q ) & \SU_3(q) & 3 & q = 2^{2f+1} > 2 \\   \hline
\text{\rm V}    & E_6^{\varepsilon}(q)_{\rm sc} & G & 3 & q > 2 \text{\rm\ if\ } \varepsilon = -1\\ \hline
\text{\rm VI} & E_6^{-\varepsilon}(q)_{\rm sc} & (\SL_3^\varepsilon(q) \circ_3 \SL_3( q^2 )).3 & 3 & q > 2 \text{\rm\ if\ } \varepsilon = 1 \\ \hline
\begin{array}{c} \text{\rm VII} \\ \text{\rm VIII} \end{array} & E_7(q)_{\rm sc} & 
\begin{array}{c} (\SL_3^\varepsilon(q) \circ_3 \SL_6^\varepsilon(q)).3 \\
([q - \varepsilon] \circ_3 E_6^\varepsilon(q)_{\rm sc}).3 \end{array} & 3 & \text{none} \\ \hline
\begin{array}{c} \text{\rm IX} \\ \text{\rm X} \end{array} & E_8( q ) & 
\begin{array}{c} 3.\PSL_9^\varepsilon(q).3 \\
(\SL_3^\varepsilon(q) \circ_3 E_6^\varepsilon(q)_{\rm sc}).3 \end{array} & 3 & 
\begin{array}{c} a \geq 2 \\ \text{none} \end{array} \\ \hline
\begin{array}{c} \text{\rm XI} \\ \text{\rm XII} \end{array} & E_8(q) & \begin{array}{c}
(\SL_5^\varepsilon(q) \circ_5 \SL_5^\varepsilon(q)).5  \\
\SU_5( q^2 ) \end{array} & 
\begin{array}{c} 5 \\ 5 \end{array} &
\begin{array}{c} 5 \mid q - \varepsilon \\ 5 \mid q \pm 2 \end{array} \\ \hline
\text{\rm XIII}   & E_6^{\varepsilon}(q)_{\rm sc} &
([q - \varepsilon] \circ_{[5\eta]} (\SL_5^\varepsilon(q) \times \SL_2(q))).[5\eta] & 5 & 5 \mid q - \varepsilon \\ \hline
\begin{array}{c} \text{\rm XIV} \\ \text{\rm XV} \end{array} & E_7(q)_{\rm sc} & 
\begin{array}{c} ([q - \varepsilon] \circ_{[5\tau]} (\SL_5^\varepsilon(q) \times \SL_3^{\varepsilon}(q))).[5\tau] \\
([q - \varepsilon] \circ_{7} \SL_7^\varepsilon(q)).7 \end{array} & 
\begin{array}{c} 5 \\ 7 \end{array} & 
\begin{array}{c} 5 \mid q - \varepsilon \\ 7 \mid q - \varepsilon \end{array} \\ \hline
\text{\rm XVI} & E_8( q ) &  
([q - \varepsilon] \circ_{[7\eta]} (\SL_7^\varepsilon(q) \times \SL_2(q))).[7\eta] & 7 & 7 \mid q - \varepsilon
\rule[- 4pt]{0pt}{14pt} \\ \hline\hline
\end{array}
$$

$$
\eta := \gcd( 2, q - 1), \tau := \gcd(3, q - \varepsilon)
$$
\smallskip
\caption{\label{D1Centralizers} The possible $D_1$-centralizers }
\end{table}

\addtocounter{thm}{1}
\begin{lem}
\label{ListOfLs}
{\rm (a)} Suppose that $p$ is bad for~$\bG$. Then~$L$ is one of the groups 
listed in {\rm Cases~I}--{\rm XII} of {\rm Table~\ref{D1Centralizers}}. If~$L$ 
is as in {\rm Case~IX}, the commutator subgroup $L' := [L,L]$ is isomorphic to
$\SL_9^{\varepsilon}(q)/Y$, where~$Y$ is the central subgroup of
$\SL_9^{\varepsilon}(q)$ of order~$3$, and $[L\colon\!L'] = 3$. This is
indicated by the notation $L = 3.\PSL_9^{\varepsilon}(q).3$.

In particular,~$L$ is quasisimple if and only if~$L$ is as in one of the 
Cases {\rm II, IV, V} or~{\rm XII}.

{\rm (b)} Suppose that $p$ is good for~$\bG$. Then~$L$ is one of 
the groups listed in {\rm Cases~XIII}--{\rm XVI} of 
{\rm Table~\ref{D1Centralizers}}.

{\rm (c)} Suppose that~$L$ is not quasisimple and not as in {\rm Case~IX}. 
If $\bL$ is not semisimple, put $\bL_1 := Z^{\circ}( \bL )$ and 
$\bL_2 := [\bL,\bL]$. If $\bL$ is semisimple, it has exactly two simple 
components $\bL_1, \bL_2$. Then $\bL_i \leq \bL$, $i = 1, 2$, are closed 
connected $F$-stable subgroups of~$\bL$ such that $\bL = \bL_1\bL_2$, 
$[\bL_1,\bL_2] = \{ 1 \}$, and $\bZ := \bL_1 \cap \bL_2$ is finite and cyclic. 
Moreover, setting $L' := L_1L_2$, the following statements hold.
\begin{itemize}
\item[{\rm (i)}] We have $L' \unlhd L$ and $[L\colon\!L'] = |Z|$.
\item[{\rm (ii)}] Let~$\bT$ be an $F$-stable maximal torus of~$\bL$. Then there
is $x \in T$ such that $L = \langle L', x \rangle$. In particular, $L = L'T$.
\item[{\rm (iii)}] If~$\bL$ is semisimple, then the elements of $L \setminus L'$ 
act as inner-diagonal automorphisms 
on~$L_i$ for $i = 1, 2$.
\end{itemize}
In {\rm Table~\ref{D1Centralizers}}, we write $L = (L_1 \circ_Z L_2).Z$, 
with $L' = L_1 \circ_Z L_2$, a central product of~$L_1$ and~$L_2$ with an 
amalgamated center of order~$|Z|$.
\end{lem}
\begin{proof}
(a) This can be 
found in~\cite[Tables~$4.7.3$A,B]{Gor} or~\cite{LL3}, except for 
the detailed structural description of the groups~$L$. Apart from Case~IX, the 
latter follows from~(c). Suppose that $p = 3$ and the semisimple component 
of~$\bL$ is of type~$A_8$. By~\cite[Table~$4.7.3$A]{Gor}, the case $a = 1$ 
yields $L = Z(L) \times \PSL_9^{\varepsilon}(q)$ with $|Z(L)| = 3$. This would 
imply that $D = Z( L )$, contrary to Hypothesis~\ref{NotaHypo}(c). Thus 
$a \geq 2$, so that $Z( \SL_9^{\varepsilon}(q) )$ is cyclic of order~$9$, and 
the structure of~$L$ is as indicated.

(b) 
Suppose that $p$ is good for~$\bG$. Then $\bG$,~$p$ and~$q$ satisfy the
conditions given in 
Proposition~\ref{QuasisimpleLieTypeNonExceptionalMultiplier}.
Notice that 
$Z(L) \leq Z(H)$, so that the Sylow $p$-subgroup of $Z(L)$ is cyclic by 
Lemma~\ref{CriteriaForH}(b). Using this and the tables of~\cite{LL}, combined
with the condition $p \mid |[\bL,\bL]|$ of Hypothesis~\ref{NotaHypo}(f), we 
obtain the possible $D_1$-centralizers~$L$ given in Table~\ref{D1Centralizers}.

(c) 
The first statements follow from general principles; see, 
e.g.\ \cite[$1.1.13$]{GeMa}.
Also, $\bZ \leq Z( \bL_2 )$, and, as~$Z( \bL_2 )$ is finite and cyclic in each 
case, the same holds for~$\bZ$. 

Clearly, $L' \unlhd L$ and $Z = L_1 \cap L_2$. It follows from 
\cite[Proposition~$1.4.13$(c)]{GeMa}, applied to the isogeny
$\bL_1 \times \bL_2 \rightarrow \bL, (x_1,x_2) \mapsto x_1x_2$, that
$|L| = |L_1||L_2|$. Thus~$L'$ has index~$|Z|$ in~$L$, as
$|L_1 \cap L_2| = |Z|$. This gives~(i).

Let~$\bT$ be an $F$-stable maximal torus of~$\bL$. By the isogeny mentioned 
above,~$\bT$ is of the form $\bT_1\bT_2$ for $F$-stable maximal tori~$\bT_i$ 
of~$\bL_i$, $i = 1, 2$. Moreover, $Z \leq \bZ \leq Z( \bL_1 ) \cap Z( \bL_2 ) 
\leq \bT_1 \cap \bT_2$. Let $z \in Z$ be a generator of $Z$. By the 
Lang-Steinberg theorem, there are $x_i \in \bT_i$, $ i = 1, 2$, such 
that $x_1^{-1}F(x_1) = z = x_2F(x_2^{-1})$. Thus $x := x_1x_2 \in \bT^F = T$. 
We claim that $L = \langle L', x \rangle$. Let $j$ denote the smallest
positive integer with $x^j \in L'$. Thus $x_1^j x_2^j = x^j = y_1y_2$ with 
$y_i \in L_i$ for $i = 1, 2$. It follows that $y_1^{-1}x_1^j = y_2x_2^{-j}
\in \bL_1 \cap \bL_2 = \bZ$. Let $c := [\bZ\colon\!Z]$. Then 
$(y_1^{-1}x_1^j)^c \in Z$. It follows that $x_1^{jc} \in L$. Now observe that
$\gcd( c, |Z| ) = 1$, since $|\bZ|$ is either a prime or the product of two 
distinct primes. Thus $x_1^j \in L$. Hence $z^j = x_1^{-j}F( x_1^j ) = 1$, 
and so $j = |Z|$. This proves our claim and thus~(ii). 

Now suppose that~$\bL$ is semisimple. By the very definition of inner-diagonal 
automorphisms,~$x$ acts as an inner-diagonal automorphism on each of~$L_1$ 
and~$L_2$. This proves~(iii).
\end{proof}

If~$\bL$ is semisimple but not simple, we choose the notation such that~$L_1$ is 
the first central factor in the respective Cases III, VI, VII, X or XI of 
Table~\ref{D1Centralizers}. We do not claim at this stage, that all the 
groups~$L$ listed in this table do occur as~$C_G(D_1)$. This may not be the case 
for small values of~$q$. 

\addtocounter{subsection}{1}
\subsection{The quasisimple case}
Here, we consider those cases of Table~\ref{D1Centralizers}, in which~$L$ 
is quasisimple.

\addtocounter{thm}{1}
\begin{prop}
\label{AllLI}
Suppose that $(G,L)$ is as in one of the Cases~{\rm II, IV} or~{\rm XII} of 
{\rm Table~\ref{D1Centralizers}}, so that $L$ is quasisimple and $L \lneq G$. 
Then $W(\bc) \cong k$. 
\end{prop}
\begin{proof}
This follows from \cite[Corollary~$3.32$(a)]{HL26}.
\end{proof}

\begin{lem}
\label{CentralizersOfDInCaseV}
Suppose that $(G,L)$ is as in Case~{\rm V} of {\rm Table~\ref{D1Centralizers}}, 
so that $L = G$ is quasisimple and $p = 3$. Then $|D| \in \{ 3, 3^a \}$. 

Suppose that $a \geq 2$ and that $|D| = 3^a$. Let~$\bT$ be an $F$-stable 
maximal torus of~$\bH$ such that the Sylow $3$-subgroup~$P$ of~$T$ is cyclic. 
Then $|P| = 3^a$, so that $D = P$; all possibilities for such pairs $(H,T)$, up 
to conjugation in~$G$, are listed in {\rm Table~\ref{AllH}} of 
{\rm Appendix~\ref{TableOfDefectGroupCentralizers}}. 
Finally, $C_G( t ) = H$ for all $t \in D$ with $|t| > 3$.
\end{lem}
\begin{proof}
According to \cite[Tables~$3$,~$4$]{ADH18}, the only cyclic radical 
$3$-subgroups of~$G$ are conjugate to~$Z(G)$ or to one of $R_{87}$,~$R_{88}$, 
where the latter have order~$3^a$ and only occur for $a \geq 2$. The 
centralizers of $R_{87}$ and~$R_{88}$ are given in~\cite[Table~$4$]{ADH18}. 
(Note the typo in the entry for $R_{87}$ in \cite[Table~$4$]{ADH18}: the 
semisimple component of $C_G(R)$ is $\Spin_{10}^{\varepsilon}(q)$.) The groups 
$C_G(R)$ for $R \in \{R_{87}, R_{88} \}$ are easily located in the 
tables~\cite{LL}. All statements but the last, and the entries in 
Table~\ref{AllH} follow from~\cite{LL} and~\cite{LL4}. In either case for~$H$, 
the $3$-elements of other class types in the center of~$H$ are central in~$G$
(once more by inspecting~\cite{LL}), so that the last statement also follows.
\end{proof}

\addtocounter{subsection}{2}
\subsection{The central product case}
In this subsection we assume that~$L$ is not quasisimple and~$(G,L)$ is not as 
in Case~IX, so that~$(G,L)$ is as in one of the cases I, III, VI, VII, VIII, 
X, XI, or XIII -- XVI of Table~\ref{D1Centralizers}.

\addtocounter{thm}{1}

\begin{lem}
\label{InnerDiagonalInvariance}
Let $\bC := \bL_2$, where~$\bL_2$ is as in one of the cases~{\rm III}, {\rm VI}, 
{\rm VII}, {\rm X} or~{\rm XI}. Let~$\bd$ denote a $p$-block of~$C$ with a 
non-trivial cyclic defect group. Then there is $\chi \in \Irr( \bd )$ which 
is invariant under every inner-diagonal automorphism of~$C$.
\end{lem}
\begin{proof}
Let $\chi \in \Irr( \bd )$. 
By \cite[Corollary~$3.32$(a)]{HL26} and Lemma~\ref{CentralizersOfDInCaseV}, we
have 
$$(|C|/\chi(1))_p \in \{ p, p^a \}.$$ 
The claim now follows from an inspection of the character degrees of $C$, which 
are given in~\cite{LL2}.

Here is a more conceptual proof. Let $(\bC^*,F)$ denote a pair dual 
to~$(\bC,F)$. Let $\nu\colon \bC \rightarrow \tilde{\bC}$ be a regular embedding
and let $\nu^*\colon \tilde{\bC}^* \rightarrow \bC^*$ be a morphism dual 
to~$\nu$.  Let $s \in C^*$ be a semisimple $p'$-element such that $\Irr( \bd ) 
\cap \mathcal{E}( C, s ) \neq \emptyset$, and let $\chi \in \Irr( \bd ) \cap 
\mathcal{E}( C, s )$. Choose $\tilde{s} \in \tilde{C}^*$ with 
$\nu^*( \tilde{s} ) = s$. Then~$\chi$ is a constituent of 
$\Res^{\tilde{C}}_C( \tilde{\chi} )$ for some 
$\tilde{\chi} \in \mathcal{E}( \tilde{C}, \tilde{s} )$; see
\cite[Proposition~$2.6.16$]{GeMa}. Since~$s$ is a $p'$-element and 
$|Z( C )| \mid 2p$, we have $|A_{\bC^*}( s )^F| \in \{ 1, 2 \}$, see 
\cite[\S~$2.5.1$]{HL25}. It follows from \cite[Lemma~$2.6.20$ and
Theorem~$2.6.22$]{GeMa}, that $\Res^{\tilde{C}}_C( \tilde{\chi} )$ has at
most two irreducible constituents. In particular the orbit of~$\chi$ 
under~$\tilde{C}$ has length at most two. As~$\tilde{\bC}$ maps surjectively
onto ${(\bL_2)}_{\rm ad}$, the inner-diagonal automorphisms of~$C$ are realized 
by conjugation with elements of $\tilde{C}$. Since a non-trivial inner-diagonal 
automorphism of~$C$ maps to an element of order~$p$ in~$\Out(C)$, this proves 
our assertion.
\end{proof}

\begin{lem}
\label{Sylow3SubgroupsofToriOfL}
Let~$\bT$ be an $F$-stable maximal torus of~$\bL$ such that the Sylow
$p$-subgroup $P$ of~$T$ is cyclic. Then $|P| = p^{a+1}$ and~$\bT$ belongs to one 
of the $G$-conjugacy classes of maximal tori listed in {\rm Columns} $2$--$4$ of 
{\rm Table~\ref{AllH}}.

Every maximal torus of $L$ listed in {\rm Column}~$4$ of this table has a cyclic 
Sylow $p$-subgroup.
\end{lem}
\begin{proof}
In Case~I, use the structure of the maximal tori of $\SL_3^{\varepsilon}(q)$,
together with \cite[Table~$1.1$]{DeMi}; see also~\cite{LL4}. In the other cases,
the maximal tori of~$G$ contained in~$L$ are listed in the tables~\cite{LL}.
Our claim follows from the structure of these tori given in~\cite{LL4}.
\end{proof}

\begin{prop}
\label{AllLII}
Let~$L'$ be the normal subgroup of $L$ exhibited in 
{\rm Lemma \ref{ListOfLs}(c)}. Let~$\bc'$ be a $p$-block of~$L'$ covered 
by~$\bc$, and suppose that~$D$ is chosen so that $D \cap L'$ is a defect group 
of~$\bc'$. 

{\rm (a)} If $D \leq L'$, then $W( \bc ) \cong k$.

{\rm (b)} Suppose that $D \cap L' \lneq D$. Then $|D| = p^{a+1}$ and there is an 
$F$-stable maximal torus~$\bT$ 
of~$\bL$ such that~$D$ is a Sylow $p$-subgroup of~$T$. The triple $(L,H,T)$ is
one of the instances listed in {\rm Table~\ref{AllH}}.

{\rm (c)} Suppose that $W( \bc' ) \not\cong k$. Then $a \geq 2$ and $(G,L)$ is 
as in one of the Cases~{\rm VII} or~{\rm X}. Also,
$W( \bc' ) \cong W_{D \cap L'}( \bc_2 )$, where~$\bc_2$ is a block of
$L_2 \leq L'$ with defect group $D \cap L'$, and covered by~$\bc'$.
\end{prop}
\begin{proof}
We begin with some preliminary remarks; the notation introduced hereby will be 
used throughout our proof. 
By Lemma~\ref{ListOfLs}(c), there is a normal subgroup 
$L^{\sharp} \unlhd L$ with $[L^{\sharp}\colon\!L'] = p$. Let $\bc^{\sharp}$
denote a block of $L^{\sharp}$ covered by~$\bc$ and covering $\bc'$. Since 
$[L\colon\!L^{\sharp}]$ is prime to~$p$, we have $D \leq L^{\sharp}$. Hence 
$W( \bc ) \cong W( \bc^{\sharp} )$ by \cite[Corollary~$4.4$]{HL24}. Once more by 
Lemma~\ref{ListOfLs}(c), we have $L' = L_1L_2$ with $[L_1,L_2] = \{ 1 \}$.
For $i = 1, 2$, let~$\bc_i$ be a block of~$L_i$ covered
by~$\bc'$. Every $\psi \in \Irr( \bc' )$ is of the form $\psi = \psi_1\psi_2$ with
$\psi_i \in \Irr( \bc_i )$ for $i = 1, 2$.

By Lemma~\ref{CentralProducts}(d), applied to~$L'$, there exists 
$i_0 \in \{ 1, 2 \}$ such that $D \cap L'$ is a defect group of the 
block~$\bc_{i_0}$ of $L_{i_0}$, and $W( \bc' ) \cong W( \bc_{i_0} )$.

Suppose that $(G,L)$ is as in one of the Cases~VIII or 
XIII -- XVI. Then the Sylow $p$-subgroup~$P$ of~$L_1$ is a central $p$-subgroup 
of~$L'$ of order~$p^a$, so $P \leq D \cap L'$. Hence $P \leq L_1 \cap L_{i_0}$. 
This implies $i_0 = 1$ if $a \geq 2$. Suppose that $a = 1$ and $i_0 = 2$. 
Then $|D| \in \{ p, p^a \} = \{ p \}$ by Lemma~\ref{CentralizersOfDInCaseV} in 
Case~VIII, and by
\cite[Corollary~$3.32$(a)]{HL24} and its analogue for $p = 7$ in Cases 
XIII -- XVI. Hence $D \leq Z( L_2 ) \leq Z( L' )$ and thus $W( \bc' ) \cong k$.
Moreover, $|D| = p^a$ if $D \leq L'$, and $|D| = p^{a+1}$, otherwise.

Suppose that we are in one of the cases III, VI, VII, X, or XI. The elements of 
$L \setminus L'$ act as inner-diagonal automorphisms on each of~$L_i$ by
Lemma~\ref{ListOfLs}(c)(iii). Thus there is an $L$-invariant
$\psi \in \Irr( \bc' )$ by Lemma~\ref{InnerDiagonalInvariance} (observe
that~$L_1$ is isomorphic to some~$L_2$, though in a different case in general).
Then $D \cap L' \lneq D$ by Lemma~\ref{CentralProducts}(b), applied 
to~$L^{\sharp}$.

(a) Suppose that $D \leq L'$. Then $W( \bc ) \cong W( \bc' )$ by 
\cite[Corollary~$4.4$]{HL24}. By the preliminary remarks, we are in one of the 
Cases~I, VIII or XIII -- XVI. If $|D| = p$, we have $D \unlhd L$, contradicting 
Hypothesis~\ref{NotaHypo}(c). Thus assume that $|D| > p$. This implies $i_0 = 2$ 
in Case~I, and $W( \bc' ) \cong W( \bc_2 ) \cong k$ by 
\cite[Corollary~$3.32$(a)]{HL26}. In the other cases, we have already proved 
$W( \bc' ) \cong k$ above.

(b) We first show that $|D| = p^{a+1}$. By the preliminary remarks, this holds 
if~$(G,L)$ is as in one of the Cases~VIII or XIII -- XVI. Thus assume 
that~$(G,L)$ is as in one of the other cases, I, III, VI, VII, X, or XI. By 
\cite[Corollary~$3.32$(a)]{HL26} and Lemma~\ref{CentralizersOfDInCaseV}, the 
defect group~$D \cap L'$ of~$\bc_{i_0}$ has order~$p$ or~$p^a$; hence 
$|D| = p^2$ or $|D| = p^{a+1}$.

Recall that $\bH = C_{\bL}( D ) = C_{\bG}( D )$. By 
Lemma~\ref{CriteriaForH}(d), the center of $H$ contains exactly $p - 1$ 
elements~$s$ with $C_{\bG}( s ) = \bL$. In order to exploit this fact, let 
$\bC = C_{\bG}( t )$, where $t \in G$ is semisimple, such that $Z(C)$ 
contains exactly $p - 1$ elements whose centralizer in~$\bG$ is $G$-conjugate 
to~$\bL$. By inspection of the tables~\cite{LL} and by~\cite{DeMi}, we find 
that one of the following statements holds:
\begin{itemize}
\item[(i)] $\bC$~contains one of the tori listed in Columns $2$--$4$ of 
Table~\ref{AllH} in the respective case;
\item[(ii)] $p^2 \nmid |Z(C)|$;
\item[(iii)] $p^3 \mid |Z(C)|$;
\item[(iv)] the Sylow $3$-subgroup of~$Z(C)$ is not cyclic.
\end{itemize}
Now~$\bH$, being among the groups~$\bC$, must satisfy one of the conditions
analogous to~(i)--(iv) above.
Aiming at a contradiction, suppose that $|D| \neq p^{a+1}$. Then $|D| = p^2$ and 
$a > 1$  as $2 \neq a + 1$. As~$\bH$ does not satisfy any of the 
conditions~(ii),~(iii) or~(iv) by Lemma~\ref{CriteriaForH}(b), it must 
satisfy~(i). By Lemma~\ref{Sylow3SubgroupsofToriOfL}, all of the listed tori 
have a cyclic Sylow $p$-subgroup of order~$p^{a+1}$. Moreover, we have $L = L'T$ 
for every $F$-stable maximal torus~$\bT$ of~$\bL$ by Lemma~\ref{ListOfLs}(c). 
Lemma~\ref{CriteriaForH}(e) then implies that $|D| = p^{a+1}$, a contradiction. 
This completes the proof that $|D| = p^{a+1}$.

We now prove the remaining statements. Once more using the tables in~\cite{DeMi} 
respectively~\cite{LL}, we find the candidates for~$\bH$, applying the criteria 
of Lemma~\ref{CriteriaForH}(a)--(d). We can restrict our search to those 
centralizers, all of whose maximal tori lie in~$\bL$ and have elements of order 
$p^{a+1}$; see Lemma~\ref{CriteriaForH}(a),(b). These tori are determined in a
precomputation using the tables~\cite{LL4}. This search yields exactly the 
corresponding entries in Table~\ref{AllH}. We have already observed above, that
the listed tori have cyclic Sylow $p$-subgroups.

(c) Suppose that $W( \bc' ) \not\cong k$. By the preliminary remarks, $(G,L)$ is 
as in one of the Cases~I, III, VI, VII, X, or XI. Also, $W( \bc_1 ) \not\cong k$ 
or $W( \bc_2 ) \not\cong k$. In particular, $|D \cap L'| > p$, as otherwise 
$D \cap L' \leq Z( L_i )$ for $i = 1, 2$. Lemma~\ref{CentralizersOfDInCaseV} and 
\cite[Corollary~$3.32$(a)]{HL26} imply that $a \geq 2$, and that $(G,L)$ is as 
in one of the Cases~VII or~X. The last statement follows from the preliminary
remarks.
\end{proof}

\addtocounter{subsection}{3}
\subsection{The almost quasisimple case} Here, we assume that $(G,L)$ is as in 
Case~IX, so that $p = 3$ and $a \geq 2$.

\addtocounter{thm}{1}
\begin{prop}
\label{AllLIII}
Suppose that $(G,L)$ is as in Case~{\rm IX}. 

Then $|D| = 3^a$, and~$\bc$ is strictly regular with respect to some maximal 
torus~$T$ of~$L$. Moreover, $(L, H, T)$ is one of the cases listed in 
{\rm Table~\ref{AllH}}.

Let $L' = [L,L]$ denote the commutator subgroup of~$L$, and let~$\bc'$ be a 
block of~$L'$ covered by~$\bc$. Assume that~$D$ is chosen such that~$D \cap L'$ 
is a defect group of~$\bc'$. Then $D \cap L' \lneq D$ and $W( \bc' ) \cong k$.
\end{prop}
\begin{proof}
By~\cite{LL} we have $|Z(L)| = 3$. Thus $|D| \geq 9$ by 
Hypothesis~\ref{NotaHypo}(c). By Lemma~\ref{ListOfLs}(a), we have 
$L' \cong \SL_9^{\varepsilon}( q )/Y$, where~$Y$ is the central subgroup of 
$\SL_9^{\varepsilon}( q )$ of order~$3$. The defect groups of the block of 
$\SL_9^{\varepsilon}( q )$ dominating~$\bc'$ are central (of order~$9$), or 
cyclic of order~$3^a$; see \cite[Remark~$3.33$]{HL26}. Hence 
$|D \cap L'| \in \{ 3, 3^{a-1} \}$. Thus if $a = 2$, we have 
$D \cap L' = Z( L )$, and so $W( \bc' ) \cong k$. Moreover, $|D| = 9 = 3^a$ and 
$D \cap L' \lneq D$ in this case.

Now $|L|_3 = 3^{8a+4}$. Let $\chi \in \Irr( \bc )$. If $|D| = 9$, we have
$\chi(1)_3 = 3^{8a + 2}$. If $|D| > 9$, then $a \geq 3$ and 
$3^a \geq |D| \geq 3^{a-1}$. In this case, we must have 
$3^{7a + 5} \geq \chi(1)_3 \geq 3^{7a + 4}$. The character degrees of~$L$ are 
available in~\cite{LL2}. Since $a \geq 2$, it is easy to identify the character 
degrees of~$L$ satisfying the above conditions. All of these are degrees of 
irreducible Deligne-Lusztig characters, so that~$\bc$ is strictly regular; the 
order of the corresponding tori can be determined from~$\chi(1)$.

To prove the remaining statements, suppose first that $a \geq 3$. Then, by the
inspection of the character degrees, the bounds $3^{7a + 5} \geq \chi(1)_3 
\geq 3^{7a + 4}$ imply $\chi(1)_3 = 3^{7a + 4}$, so that $|D| = 3^a$ in these 
cases. In particular, $D \cap L' \lneq D$ as claimed. Moreover, 
$Z( L' ) \lneq D \cap L'$, and so $W( \bc' ) \cong k$ by 
\cite[Remark~$3.33$]{HL26}. The maximal tori yielding the degrees with
$3$-part equal to $3^{7a + 4}$ are exactly those listed in Table~\ref{AllH}. The 
corresponding centralizers~$H$ can be determined from~\cite{LL}, using 
Lemma~\ref{CriteriaForH}.

Now suppose that $a = 2$, so that $7a + 4 = 8a + 2$. The bound 
$\chi(1)_3 = 3^{8a + 2}$ yields the same tori as under the condition $a \geq 3$, 
plus one additional one. This is a torus of order $\phi_3\phi_9$ if 
$\varepsilon = 1$, respectively $\phi_6\phi_{18}$ if $\varepsilon = -1$. 
However, these tori do not have cyclic Sylow $3$-subgroups by~\cite{LL4}, so 
that~$D$ cannot be isomorphic to a Sylow subgroup thereof.
\end{proof}

\addtocounter{subsection}{1}
\subsection{Regular blocks}
\label{StrictlyRegularBlocks}
We continue with the determination of the invariants $W( \bc )$, featuring the
case when~$\bc$ is regular. Recall the definition of regular blocks from
{\rm \cite[Definition~$2.5.14$]{HL25}}. We begin with two general results.

\addtocounter{thm}{1}
\begin{lem} 
\label{NonRegularBlocksPrep}
Let $(L,H)$ be one of the pairs listed in {\rm Table~\ref{AllH}} (excluding the
{\rm Cases $\overline{\text{\rm V}}.i^{\varepsilon}, i = 1, 2$}).

{\rm (a)} The group~$\bH$ is a regular subgroup of~$\bG$, and hence of~$\bL$,
unless~$(L,H)$ is as in one of the Cases~{\rm VIII.$2^{\varepsilon}$}
or~{\rm X.$4^{\varepsilon}$}. In any case,~$\bH$ is a regular subgroup of~$\bL$.

{\rm (b)} The center of~$\bH$ is connected, unless~$(L,H)$ is as in
one of the Cases {\rm VII.$2^{\varepsilon}$, VII.$3^{\varepsilon}$,
VIII.$2^{\varepsilon}$} or {\rm X.$4^{\varepsilon}$}.
In the first two of these cases,
$$|Z( \bH )/Z^{\circ}( \bH )| = \gcd( 2, q - 1 ).$$
In the latter two cases,
$$|Z( \bH )/Z^{\circ}( \bH )| = |Z(H)|/|Z^{\circ}(H)| = 3$$
(recall that we assume $p \nmid q$).

{\rm (c)} Let $(L,H)$ be as in Case {\rm VIII.$1^{\varepsilon}$}.
Then $H = [H,H] \times Z(H)$.
\end{lem}
\begin{proof}
(a) The group~$\bH$ is regular in~$\bG$, respectively~$\bL$, if a base of the 
root system of~$\bH$ is a subset of a base of the root system of~$\bG$,
respectively~$\bL$. In Case~I,~$\bH$ is conjugate to an $F$-stable Levi subgroup 
of~$\bG$ corresponding to the central node of the Dynkin diagram associated 
to~$\bG$. In the other cases, the assertion can be read off from the tables 
in~\cite{LL}, which give corresponding bases of root systems.

(b) This follows from~(a) if~$\bG$ has connected center; see
\cite[Proposition~$8.1.4$]{C2}. In the other cases, we use Chevie
(see \cite{chevie} and~\cite{Michel}) to compute~$Z( \bH )$.

(c) This is clear, as $[H,H] = {^3\!D}_4(q)$ is a simple group.
\end{proof}

\begin{lem}
\label{RegularBlocksLemI}
Let $(L,H)$ be one of the pairs listed in {\rm Table~\ref{AllH}} (excluding the
{\rm Cases $\overline{\text{\rm V}}.i^{\varepsilon}, i = 1, 2$}).

Let~$\bc_0$ denote a Brauer correspondent of~$\bc$ in~$H$. Then~$\bc$ is 
regular, respectively strictly regular, if and only if~$\bc_0$ is.
\end{lem}
\begin{proof}
Notice that~$\bH$ is a regular subgroup of~$\bL$ by 
Lemma~\ref{NonRegularBlocksPrep}(a), and that $N_L( H )/H$ is a $p$-group by 
Lemma~\ref{CentralProducts}(a).

Let $s \in H^*$ be a semisimple $p'$-element with 
$\Irr( \bc_0 ) \subseteq \mathcal{E}_p( H, s )$. By
Lemma~\ref{LemmaOnBroueMichelII} we may assume that
$\Irr( \bc ) \subseteq \mathcal{E}_p( L, s )$. 
Our claims follow from 
Lemma~\ref{RegularBlocksLem}, provided $|A_{\bH^*}(s)^F| < p$. If 
$|A_{\bH^*}(s)^F| > 1$, then $Z( \bH )$ is not connected. By 
Lemma \ref{NonRegularBlocksPrep}(b), we have $p = 3$ and we are in one of the 
Cases~VII.$2^{\varepsilon}$, VII.$3^{\varepsilon}$, VIII.$2^{\varepsilon}$ 
or~X.$4^{\varepsilon}$. As~$s$ is a $3'$-element, the latter two cases cannot
occur by the results summarized in~\cite[\S~$2.5.1$]{HL25}. In the former two 
cases, we have $|A_{\bH^*}(s)^F| \leq 2 < 3$, so that we are done.
\end{proof}

We can now determine the non-trivial invariants $W( \bc )$ for regular 
blocks~$\bc$ under the additional condition that $W( \bc' ) \cong k$ 
if~$(G,L)$ is not as in Case~{\rm V}, 
where~$\bc'$ is as in {\rm Propositions~\ref{AllLII},~\ref{AllLIII}}.
By the
latter reference, this condition is automatically satisfied in Case~IX.
Recall that 
$W( \bc ) \cong k$ if~$L$ is quasisimple and~$(G,L)$ is not as in Case~{\rm V} 
of {\rm Table~\ref{D1Centralizers}}; see Proposition~\ref{AllLI}.

\begin{prop}
\label{RegularBlocksCor}
Let $(G,L)$ be one of the pairs listed in {\rm Table~\ref{D1Centralizers}}. 
Assume that~$L$ is not quasisimple or that~$(G,L)$ is as in {\rm Case~V}. 
Suppose that~$\bc$ is a regular block of~$L$ with respect to some maximal 
torus~$T$ of~$L$, and that $W( \bc ) \not\cong k$. If~$(G,L)$ is not as in 
{\rm Case~V}, assume moreover that $W( \bc' ) \cong k$ in the notation 
of {\rm Propositions~\ref{AllLII},~\ref{AllLIII}}. Then one of the following 
holds.

{\rm (a)} The triple $(G,L,H)$ is as in {\rm Case~V.$2^-$} of 
{\rm Table~\ref{AllH}}. Here, $|D| = 3^{a}$ and $W( \bc ) = W_D( \{ 1 \} )$. 

{\rm (b)} If $(G,L,H)$ is not as in {\rm (a)}, we have $p \in \{ 3, 7 \}$, 
$\varepsilon = -1$, $|D| = p^{a+1}$ and $W( \bc ) = W_D( \{ a \} )$. Moreover, 
$(G,L,H)$ corresponds to one of the {\rm Cases III.$1^-$, III.$2^-$, VI.$1^-$, 
VII.$3^-$, VIII.$2^-$, X.$1^-$, X.$4^-$, XV.$1^-$ or XVI.$1^-$} of 
{\rm Table~\ref{AllH}}. 

{\rm (c)} The torus~$T$ is one of the tori associated to $(G,L,H)$ in
{\rm Table~\ref{AllH}}; up to conjugacy in~$L$, it is unique, except in 
{\rm Case~X.$1^-$}, where there are three such tori.
\end{prop}
\begin{proof}
Since~$\bc$ is regular with respect to~$T$, we may assume that~$D$ is a Sylow 
$p$-subgroup of~$T$. 
Lemmas~\ref{CentralizersOfDInCaseV},~\ref{Sylow3SubgroupsofToriOfL} and 
Proposition~\ref{AllLIII} show that~$T$ is one of the tori described in Columns 
$2$--$4$ of Table~\ref{AllH}. This proves the first assertion of~(c).

Propositions~\ref{AllLII} and~\ref{AllLIII} yield the possibilities for the 
pairs~$(H,T)$. Using \cite[Lemmas~$2.5.18$,~$2.5.16$ and~$2.5.7$]{HL25} one can 
compute the sign of the non-exceptional character of~$\bc$ on elements of~$D$; 
in particular, the sign on a generator~$t$ of~$D$ equals 
$\omega_{\bL}( t ) = \varepsilon_{\bL}\varepsilon_{\bH}$. This sign and
the hypothesis $W( \bc' ) \cong k$ yield 
$W( \bc^{\sharp} )$ by Lemma~\ref{CentralProducts}(c) applied 
to~$L^{\sharp}$, where~$L^{\sharp}$ and~$\bc^{\sharp}$ are as in the preliminary 
remarks of the proof of Proposition~\ref{AllLII}. Since 
$W(\bc) \cong W(\bc^{\sharp})$, it suffices to compute the latter.

(a) Use Table~\ref{AllH} for Case~V, and the last statement of 
Lemma~\ref{CentralizersOfDInCaseV}. 

(b) Use Table~\ref{AllH}.

(c) The first assertion has already been shown. The second follows by 
inspection.
\end{proof}

\begin{cor}
\label{RegularBlocksCorCor}
Assume the hypothesis of {\rm Proposition~\ref{RegularBlocksCor}}. Then 
$p \in \{ 3, 7 \}$ and $\varepsilon =  - 1$. \hfill{\qedsymbol}
\end{cor}

In Proposition~\ref{RegularHBlocksAreRegularGBlocksII} below we will show that, 
under the hypothesis of Proposition~\ref{RegularBlocksCor}, the block~$\bB$ is 
regular, so that it is one of the cases of Theorem~\ref{MainTheoremA}(a) and is
thus listed in Table~\ref{ResultsI}. There are two rows in 
Table~\ref{ResultsI}, 
corresponding to the cases~VII.$1^-$ and~X.$3^-$, which are not accounted for by 
Proposition \ref{RegularBlocksCor}. This is due to our restriction 
$W( \bc' ) \cong k$ imposed there. The computation of the invariants~$W( \bc )$ 
in these cases is postponed to Subsection~\ref{TheExceptionalCases}.

\begin{lem}
\label{RegularHBlocksAreRegularGBlocksI}
Suppose that $p \in \{ 3, 7 \}$, $\varepsilon = -1$ and that~$\bT$ is one of the 
maximal tori listed in {\rm Table~\ref{ResultsI}}. Put $a' := a + 1$, 
unless~$\bT$ arises from {\rm Case~V.$2^-$}, in which case put $a' := a$. 

Let $\bT^* \leq \bG^*$ be an $F$-stable maximal torus dual to~$\bT$ and let 
$s \in T^*$ be a non-trivial $p'$-element such that $C_{G^*}( s )$ has a 
unipotent character~$\lambda$ satisfying
\begin{equation}
\label{aPrimeBound}
p^{a'}\lambda(1)_p = |C_{G^*}( s )|_p.
\end{equation}
Put $\bC^* := C^{\circ}_{\bG^*}( s )$. Then $\bC^* = \bT^*$ or $\bC^*$ is as in 
one of the cases listed in {\rm Table~\ref{Exceptions}}.
{\small
\begin{table}[t]
$$
\renewcommand{\arraystretch}{1.2}
\begin{array}{rrcccc}\\ \hline\hline
\multicolumn{1}{c}{\text{\rm Row}} & \multicolumn{1}{c}{\text{\rm Case}} 
                                   & c_{\bT} & Z^{\circ}(C^*) 
                                   & [\bC^*,\bC^*]^F & a \\ \hline\hline
1 & \text{\rm III}.1^- & C_3 & 1 & (\Sp_6(q) \circ_{\eta} \SL_2(q)).\eta & 1 \\
2 & \text{\rm III}.2^- & B_3 & 1 & \Spin_9(q) & 1 \\ \hline
3 & \text{\rm VII}.3^- & D_5(a_1) & [\phi_1] & E_6(q)_{\rm ad} & 2 \\
4 & \text{\rm VII}.3^- & D_5(a_1) & [\phi_1] & D_6(q)_{\sc ad}  & 1 \\ \hline
5 & \text{\rm X}.1^-   & D_5(a_1) & [\phi_1] & E_6(q)_{\rm sc} \times \SL_2( q ) & 2 \\
6 & \text{\rm X}.1^-   & D_5(a_1) & [\phi_1] & (\Spin^-_{10}(q) \circ_{\eta} \SL_2( q^2 )).\eta & 1 \\
7 & \text{\rm X}.1^-,3^- & \begin{array}{rr} D_5(a_1), & D_5(a_1) + A_2, \\ D_7(a_2), & E_7(a_3) \end{array} 
                              & [\phi_6] & {^2\!E}_6(q)_{\rm sc} & 5 \\
8 & \text{\rm X}.1^-  & D_5(a_1) & [\phi_1]^2 & \Spin_{12}(q)   & 1 \\
9 & \text{\rm X}.1^-  & D_5(a_1) + A_2 & [\phi_3] & E_6(q)_{\rm sc} & 2 \\
10 & \text{\rm X}.1^-  & D_5(a_1), D_5(a_1) + A_2 & [\phi_1\phi_2\phi_4\phi_6] & \SL_3( q ) & \geq 1
\\ \hline\hline
\end{array}
$$
\smallskip
\caption{\label{Exceptions} Some exceptional cases}
\end{table}
}
In all cases, $C_{\bG^*}( s )$ is connected, except in {\rm Row}~$3$ when~$q$ 
is odd and~$s$ is an involution, in which case $C^{\circ}_{\bG^*}( s )$ 
has index~$2$ in $C_{\bG^*}( s )$.
\end{lem}
\begin{proof}
Using~\cite{LL}, we find all the instances $(G^*, T^*,C_{G^*}(s))$, where 
$(G,T)$ is one of the pairs listed in Table~\ref{ResultsI}, and where~$s$ runs 
through all elements in~$T^*$ with $C^{\circ}_{\bG^*}(s) \gneq \bT^*$. If 
$p = 3$, the non-abelian composition factors of the groups~$C_{G^*}(s)$ arising 
this way are among the simple groups listed in Lemmas~\ref{SLSUp3} 
and~\ref{TypeBAndD}. Combining these with Lemma~\ref{YetToBeProved}, we find 
that~$C_{G^*}(s)$ does not have a unipotent character~$\lambda$ 
satisfying~(\ref{aPrimeBound}), except in the cases listed in the table.

If $p = 7$, the same argument shows that $\bC^* = \bT^*$ in all cases.
\end{proof}

\begin{prop}
\label{RegularHBlocksAreRegularGBlocksII}
Suppose that $p \in \{ 3, 7 \}$, $\varepsilon = -1$, that $\bc$ is a regular 
block of~$L$ with respect to the torus~$T$, and that $W( \bc ) \not\cong k$. 
Thus the four-tuple $(G,L,H,T)$ arises in the conclusion of 
{\rm Proposition~\ref{RegularBlocksCor}} or {\rm Corollary~\ref{CaseXSpecial}}. 
(In particular, the pair~$(G,T)$ is as listed in {\rm Table~\ref{ResultsI}}.) 
Then~$\bB$ is a regular block of~$G$ with respect to~$T$. 

In fact~$\bB$ is strictly regular, except for some instances in 
{\rm Case~VII}.$3^-$.
\end{prop}
\begin{proof}
Let us begin with an outline of the strategy. In a first step we show that 
there is a $p'$-element~$s$ in an $F$-stable maximal torus $\bT^* \leq \bG^*$ 
dual to~$\bT$, such that $\Irr( \bB ) \subseteq \mathcal{E}_p( G, s )$. In a 
second step we show, using Lemma~\ref{RegularHBlocksAreRegularGBlocksI}, that 
$C^{\circ}_{\bG^*}( s ) = \bT^*$. We conclude by discussing this final case.

To prove the first step, we take an indirect approach, since we cannot assume 
right away that~$\bH$ is a regular subgroup of~$\bG$ (in which case the argument 
is more straightforward; see the parenthesis at the end of this paragraph).
Let~$\bc_0$ be a Brauer correspondent of~$\bc$ in~$H$. By 
Lemma~\ref{RegularBlocksLemI}, there is an $F$-stable maximal torus 
$\bT \leq \bH$ such that~$\bc_0$ is regular with respect to~$T$.
By \cite[Lemmas~$2.5.15$, $2.5.16$]{HL25} there is a non-trivial 
$\theta \in \Irr( T )$ of $p'$-order such that $\Irr( \bc_0 )$ contains a 
constituent of $\varepsilon_{\bT}\varepsilon_{\bH}R_{\bT}^{\bH}(\theta)$. It 
follows from \cite[Proposition~$2.16$ and Lemma $2.11$]{KeMa13}, applied to the 
torus~$\bT$, that some element of $\Irr( \bB )$ occurs with non-zero 
multiplicity in $\varepsilon_{\bT}\varepsilon_{\bG}R_{\bT}^{\bG}(\theta)$. 
Choose an $F$-stable maximal torus $\bT^* \leq \bG^*$ and $s \in T^*$ such that
$(\bT^*,s)$ and $(\bT,\theta)$ are in duality. Then
$\Irr( \bB ) \subseteq \mathcal{E}_p( G, s )$. 
This completes the proof of the first step.

(If $\bH$ is regular, choose a regular subgroup $\bH^* \leq \bG^*$
dual to $\bH$, an $F$-stable maximal torus $\bT^* \leq \bH^*$ and $s \in T^*$
such that $\Irr( \bc_0 ) \subseteq \mathcal{E}_p( H, s )$. As~$\bc_0$ is a 
Brauer correspondent of $\bB$, we have 
$\Irr( \bB ) \subseteq \mathcal{E}_p( G, s )$ by 
Lemma~\ref{LemmaOnBroueMichelII}). 

As~$s$ is a $p'$-element, Lemma~\ref{LemmaOnBroueMichelI} implies the existence 
of a unipotent character~$\lambda$ of $C_{G^*}( s )$, such that~$\lambda(1)$
and $|C_{G^*}(s)|$ satisfy Equation~(\ref{aPrimeBound}). Since~$\theta$ is 
non-trivial, $s \neq 1$. Thus $\bC^* := C^{\circ}_{\bG^*}( s )$ is one of the 
groups in the conclusion of Lemma~\ref{RegularHBlocksAreRegularGBlocksI}.

Assume first that $\bC^* \gneq \bT^*$. Then $p = 3$ and~$(G,H, T, s,\bC^*)$ is 
one of the instances listed in Table~\ref{Exceptions}. In particular,~$\bH$ is a 
regular subgroup of~$\bG$ by Lemma~\ref{NonRegularBlocksPrep}(a), and we get an 
embedding $\bT^* \leq \bH^* \leq \bG^*$ for a suitable regular subgroup~$\bH^*$
of~$\bG^*$ dual to~$\bH$.

If $\bC^*$ is as in Rows~$1$ or~$2$ of Table~\ref{Exceptions}, use 
\cite[Table~A.5, A.2]{AHL} to see that the blocks contained in 
$\mathcal{E}_3( G, s )$ have non-cyclic defect groups, so~$\bB$ cannot be one 
of these. 

Next, suppose that~$C_{\bG^*}(s)$ is non-connected, so that $(G,H,T)$ is as in 
Case~VII.$3^-$. Moreover,~$q$ is odd and~$s$ is an involution in $T^* \cong 
[\phi_1] \times [\phi_1\phi_2\phi_4\phi_6]$. In particular,~$T^*$ contains 
exactly three involutions. By~\cite{LL}, the group~$\bH^*$ contains a regular 
subgroup~$\bH^*_1$ with $\bT^* \leq \bH^*_1$ and $[\bH^*_1,\bH^*_1]^F
\cong \SL_2( q^2 )$, such that $|Z( H^*_1 )| = \phi_1^2\phi_2\phi_6$. These
features determine $\bH^*_1$ up to conjugation in $G^*$. Also, once more 
by~\cite{LL}, the center $Z( H^*_1 )$  contains all involutions of~$T^*$.
In particular, $\bH_1^* \leq C^{\circ}_{\bH^*}( s ) = \bT^*$, a contradiction.

In all the remaining cases,~$C_{\bG^*}(s)$ is connected so that $\bC^* = 
C_{\bG^*}(s)$. Suppose that~$\bC^*$ is not a regular subgroup. Then $(G,H,T)$ 
is as in Case X.$1^-$ and~$\bC^*$ is as in Row~$6$ of Table~\ref{Exceptions}. 
As~$C^*$ contains the cyclic torus~$T'$ with $c_{\bT'} = E_7(a_1)$, the center 
$Z( C^* )$ is cyclic of order $2\phi_1$; see~\cite{LL} and~\cite{LL4}. Let 
$z \in T^*$ be a generator of $Z( C^* )$. Again by~\cite{LL}, the 
group~$\bH^*$ contains a regular subgroup~$\bH^*_1$, unique up to conjugation in 
$G^*$, with $\bT^* \leq \bH^*_1$
and $[\bH^*_1,\bH^*_1]^F \cong \SL_2( q^2 )$ such that $Z := Z( H_1^* )$ has 
index~$\phi_4$ in~$T^*$. This implies in particular, that the $1$-Sylow torus 
$[\phi_1]^3$ of~$Z$ agrees with the $1$-Sylow torus of~$T^*$. We claim that 
$z \in Z$. Once this claim is proved, we get $s \in Z$ and thus 
$\bH_1^* \leq C^{\circ}_{\bH^*}( s ) = \bT^*$, a contradiction. To establish the 
claim, notice that the number of $G^*$-conjugates of~$z$ lying in~$T^*$ 
equals~$12$, and these~$12$ elements lie in~$Z$; see~\cite{LL}. Here is a more 
direct proof. Recall from Table~\ref{AllH} that~$T^*$ has a decomposition 
$T^* = [\phi_1]^2 \times [\phi_1\phi_2\phi_4\phi_6]$. Consider the subgroup 
$S := [\phi_1]^2 \times [2\phi_1\phi_2\phi_6]$ (respecting the above 
decomposition). As $\gcd( \phi_1\phi_2\phi_6, \phi_4/2 ) = 1$, we obtain 
$T^* = S \times [\phi_4/2]$; moreover, $z \in S$ and $Z \leq S$ of index~$2$. In 
particular, the odd part of~$z$ lies in~$Z$, and it suffices to show that $z_2$, 
the $2$-part of~$z$, lies in~$Z$. The Sylow $2$-subgroup~$S_2$ of~$S$ has a 
decomposition $\langle x \rangle^2 \times \langle y \rangle$, where~$x$ and~$y$ 
are generators of the Sylow $2$-subgroups of $[\phi_1]$ and 
$[2\phi_1\phi_2\phi_6]$, respectively. Moreover, the Sylow $2$-subgroup of~$Z$ 
equals $\langle x \rangle^2 \times \langle y^2 \rangle$, as the $1$-Sylow torus 
of~$T^*$ is contained in~$Z$. Since $z_2 \in S_2$ and $|z_2| = 2|x|$ divides 
$|y|/2$, we conclude that $z_2 \in Z$.

We are left with the cases when~$\bC^*$ is a regular subgroup of~$\bG^*$.
Let~$\bC$ denote a regular subgroup of~$\bG$ dual to~$\bC^*$. We apply 
\cite[Theorem~$7.7$]{BoDaRo}, a major result by Bonnaf{\'e}, Dat and Rouquier, 
to our situation. This implies that the Jordan decomposition of characters
induces a height preserving Morita equivalence between~$\bB$ and a unipotent
block~$\bB'$ of~$\bC$ with defect group~$D$. 
Let $\lambda \in \Irr( \bB' ) \cap \mathcal{E}( C, 1 )$. Then~$\lambda$ 
satisfies the analogue of Equation~(\ref{aPrimeBound}) (with $a' = a + 1$).
Moreover,~$\lambda$ may be viewed as a unipotent character of 
$C' := [\bC,\bC]^F$; see the introduction to 
Subsection~\ref{UnipotentCharacters}. Suppose that $C' = E_6(q)_{\rm sc}$.
Then $\lambda$ is one of the characters $E_6[ \theta ]$, $E_6[ \theta^2 ]$ or 
$\phi_{80,7}$; see \cite[$13.9$]{C2}. However, these characters lie in the
principal $3$-block of~$C'$ by 
\cite[{\sc Th{\'e}or{\`e}me} A(c) and Subsection~$3.2$, p.~$351$]{En00}, so 
they cannot lie in a block with defect group~$D$. An entirely analogous 
argument rules out the case that $C' = {^2\!E}_6(q)_{\rm sc}$. Notice that
neither $E_6(q)_{\rm sc}$ nor $\SL_2( q )$ have unipotent characters of
$3$-defect~$0$ by Lemma~\ref{TypeBAndD}(c). Hence $C' = E_6(q)_{\rm sc} \times 
\SL_2( q )$ does not have unipotent blocks with cyclic defect groups, which
excludes this case. Suppose now that $C' = \Spin_{12}(q)$. 
By~\cite[p.~$31$]{DuMa25}, the block containing~$\lambda$ has $5$ unipotent 
characters, so it cannot have a cyclic defect group of order~$9$.

We finally treat the case that $[\bC^*,\bC^*]^F = \SL_3( q )$ as in Row~$10$ of 
Table~\ref{Exceptions}. By~\cite{LL}, the $G^*$-conjugacy class of a semisimple 
element of~$G^*$ with centralizer~$\bH^*$ has~$6$ representatives in~$Z( C^* )$. 
Thus there are $z, g \in G^*$ such that $C_{\bG^*}( z ) = \bH^*$ and 
$gzg^{-1} \in Z( C^* )$. Putting $s' := g^{-1}sg$, we obtain
$C_{\bG^*}( s' ) \leq \bH^*$. In particular, $C_{\bH^*}( s' ) = 
C_{\bG^*}( s' )$. Now $s' \in g^{-1}\bT^*g \leq C_{\bG^*}( s' ) \leq \bH^*$.
By~\cite{LL}, any maximal torus of~$\bH^*$ conjugate to~$\bT^*$ in~$G^*$ is 
already conjugate to~$\bT^*$ in~$H^*$; thus replacing~$s'$ by a suitable
$H^*$-conjugate, we may assume that $s' \in T^*$ so that
$s' \in \bT^* \leq C_{\bG^*}( s' ) \leq \bH^*$. Suppose that~$\bT$ 
has label $c_{\bT} = D_5( a_1) + A_2$. Since~$T^*$ is cyclic, every element
in~$T^*$ of order~$|s'|$ lies in $\langle s' \rangle \leq Z( C_{G^*}(s') )$, 
and so~$s$ cannot be regular in~$\bH^*$, a contradiction. Assume finally 
that~$\bT$ has label $c_{\bT} = D_5( a_1)$. By~\cite{LL}, the finite torus~$T^*$
contains exactly~$96$ elements of the $G^*$-conjugacy class containing~$s$.
A computation with Chevie (see \cite{chevie} and~\cite{Michel}) shows that 
$N_{H^*}( \bT^* )/T^*$ has order~$96$.
Since~$\bH$ has connected center by Lemma~\ref{NonRegularBlocksPrep}(b), we
have $C_{\bH^*}( s ) = C_{\bH^*}^{\circ}( s ) = \bT^*$, so that~$s$ is 
strictly regular in~$\bH^*$ with respect to~$\bT^*$. Thus an element of 
$N_{H^*}( \bT^* )$ fixing~$s$ must lie in~$T^*$, and hence the 
$N_{H^*}( \bT^* )/T^*$-orbit of~$s$ in~$T^*$ has order~$96$. As~$s'$
is one element in this orbit, $C_{\bH^*}( s' ) = C_{\bH^*}( s ) = \bT^*$,
contradicting $C_{\bH^*}(s') = C_{\bG^*}(s') \gneq \bT^*$.

With this final contradiction we have eventually arrived at the conclusion that 
$C^{\circ}_{\bG^*}( s ) = \bC^* = \bT^*$, and we return to our general 
assumption $p \in \{3, 7 \}$. Then~$\bB$ is regular by 
\cite[Definition~$2.5.14$(b)]{HL25} and if, moreover, 
$A_{\bG^*}( s )^F = \{ 1 \}$, then~$\bB$ is strictly regular. Since 
$p \nmid |s|$, the component group $A_{\bG^*}( s )$ is trivial or has order~$2$, 
where the latter can only occur for $\bG = E_7( \mathbb{F} )_{\rm sc}$; see 
\cite[\S~$2.5.1$]{HL25}. Also, $A_{\bG^*}( s )^F = \{ 1 \}$, if $(G,T)$ is as in 
Case~VII.$1^-$ or~VIII.$2^-$; see the tables in~\cite{LL}. It follows that~$\bB$ 
is strictly regular, except when $(G,T)$ is as in Case~VII.$3^-$ and 
$C_{G^*}( s ) = T^*.2$.
\end{proof}

\addtocounter{subsection}{6}
\subsection{Non-regular blocks}
We next aim at the classification of the cases, where~$\bc$ is not regular.
Throughout this subsection, we assume that $(G,L)$ is as in one of the Cases
I, III, V, VI, VII, VIII, X, XI, or XIII -- XVI of Table~\ref{D1Centralizers},
and that $p \in \{ 3, 5, 7 \}$. Thus the instances considered are as in 
Proposition~\ref{RegularBlocksCor}, except that we can disregard Case IX by 
Proposition~\ref{AllLIII}. In Case~V, we also assume that $|D| = 3^a$ with 
$a \geq 2$, and in the other cases we assume that $|D| = p^{a+1}$; 
cf.\ Lemma~\ref{CentralizersOfDInCaseV} and Proposition~\ref{AllLII}.

As usual, we let~$\bH^*$ denote a reductive group dual to~$\bH$.
To introduce further notation used in the following lemma, we remark that in
the tables~\cite{LL}, dual maximal tori of~$\bH$ and $\bH^*$ have the same
labels. If~$\bT$ is an $F$-stable maximal torus of~$\bH$, we write
$\bT = \bT_j$, if~$j$ is the label~$n_{\bT}$ of~$\bT$ in Table~\ref{AllH}.
Finally, we will make use of the fact that for a semisimple element $s \in H^*$,
the component group $A_{\bH^*}( s )$ is isomorphic to a subgroup of 
$Z(\bH)/Z^{\circ}(\bH)$; see~\cite[\S $2.5.1$]{HL25}. 
For more notation refer to Subsection~\ref{HowTo}. Recall in particular that we
write $H' = [ \bH, \bH ]^F$.

Suppose that $s \in H^*$ is semisimple such that $C_{\bH^*}( s )$ is a regular 
subgroup of~$\bH^*$; then choose a 
regular subgroup $C_{\bH^*}(s)^* \leq \bH$ dual to~$C_{\bH^*}(s)$. This duality 
gives rise to a linear character~$\hat{s}$ of ${C_{H^*}(s)^*}$; see
\cite[Proposition~$2.5.20$]{GeMa}. Now if~$\bT^*$ is an $F$-stable maximal torus 
of~$C_{\bH^*}(s)$, there is a dual torus~$\bT$ of $C_{\bH^*}(s)^*$, and we 
let~$\hat{s}$ also denote the restriction of $\hat{s} \in \Irr( C_{H^*}(s)^* )$ 
to $\Irr(T)$. Then $(\bT, \hat{s})$ and $(\bT^*, s)$ are in duality. 

\addtocounter{thm}{1}
\begin{lem}
\label{NonRegularBlocksLem}
Let $(L,H)$ be one of the pairs listed in {\rm Table~\ref{AllH}} (subject to 
the conditions listed at the beginning of this subsection). Let~$\bc_0$ denote a 
Brauer correspondent of~$\bc$ in~$H$, and let~$\chi_0$ denote the 
non-exceptional character of~$\bc_0$. Let $s \in H^*$ be a semisimple
$p'$-element such that $\chi_0 \in \mathcal{E}( H, s )$. 

Suppose that~$\bc$ is not regular. Then $p = 3$. 
Moreover,~$\bH$ is a regular subgroup of~$\bG$ and $C_{\bH^*}( s )$ is a 
regular subgroup of~$\bH^*$ (and thus of~$\bG^*$). Furthermore, one of the 
following situations occurs.

{\rm (a)} The pair $(L,H)$ is as in Case {\rm V.$1^{\varepsilon}$}, so that
$H' = \Spin^{\varepsilon}_{10}(q)$. Moreover,
$C_{H^*}( s ) = \SL_3^{-\varepsilon}(q) \times [\phi_1\phi_2\phi_4]$
and
$$\chi_0 = 
-\frac{\varepsilon}{3}\left( R_{\bT'}^{\bH}( \hat{s} ) 
- R_{\bT''}^{\bH}( \hat{s} ) \right),$$
with $(\bT',\bT'') = (\bT_{18},\bT_{25})$.
Finally,
$$\chi_0(1) = q \phi_{1,\varepsilon}^5 \phi_{1,-\varepsilon} 
                \phi_{3,\varepsilon} \phi_4 \phi_{5,\varepsilon} \phi_8.$$

{\rm (b)} The pair $(L,H)$ is as in Case {\rm VIII.$1^{\varepsilon}$}, so that 
$H = Z(H) \times H' = [q^3 - \varepsilon] \times {^3\!D}_4(q)$. Moreover, 
$\chi_0$ is one of two series of irreducible characters, which we now describe. 

\begin{itemize}
\item[{\rm (i)}] We have 
$C_{\bH^*}( s ) = \bH^*$, so that
$\chi_0 = \hat{s}\psi_0$, where~$\psi_0$ is a unipotent $3$-defect zero 
character of~${^3\!D}_4(q)$. Let $\chi_0'$ denote the projection of~$\chi_0$
to the set of uniform functions of~$H$. Then
$$\chi_0' = \varepsilon( -\frac{1}{12}R_{\bT'}^{\bH}( \hat{s} ) 
                        - \frac{1}{6}R_{\bT''}^{\bH}( \hat{s} )
                        + \frac{1}{4}R_{\bT'''}^{\bH}( \hat{s} ) ),$$
where $(\bT',\bT'',\bT''') = (\bT_{17},\bT_{20},\bT_{29})$ if $\varepsilon = 1$,
and $(\bT',\bT'',\bT''') = (\bT_{47},\bT_{50},\bT_{59})$ if $\varepsilon = -1$.
Finally,
$$\chi_0(1) = \frac{1}{2}q^3 \phi_{1,\varepsilon}^2 \phi_{3,\varepsilon}^2.$$

\item[{\rm (ii)}] We have 
$C_{H^*}( s ) 
\cong 
\SL_3^{-\varepsilon}(q) \times [\phi_{1,\varepsilon}\phi_3\phi_6]$.
Also,
$$\chi_0 = 
\frac{\varepsilon}{3}\left( R_{\bT'}^{\bH}( \hat{s} ) 
- R_{\bT''}^{\bH}( \hat{s} ) \right),$$
with~$\bT'$ and $\bT''$ as in~{\rm (i)}. Finally,
$$\chi_0(1) = q \phi_{1,\varepsilon}^2 \phi_{3,\varepsilon}^2 \phi_{12}.$$
\end{itemize}

{\rm (c)} The pair $(L,H)$ is as in Case {\rm X.$1^{\varepsilon}$}, so that
$H' = \Spin^{\varepsilon}_{10}(q)$. Moreover,
$C_{H^*}( s ) = \SL_3^{-\varepsilon}(q) 
\times [\phi_1\phi_2\phi_{3,\varepsilon}\phi_4]$
and
$$\chi_0 = 
\frac{\varepsilon}{3}\left( R_{\bT'}^{\bH}( \hat{s} ) 
- R_{\bT''}^{\bH}( \hat{s} ) \right),$$
with $(\bT',\bT'') = (\bT_{95},\bT_{99})$ if $\varepsilon = 1$, and
$(\bT',\bT'') = (\bT_{96},\bT_{99})$ if $\varepsilon = -1$.
Finally, $\chi_0(1)$ is as in~{\rm (b)(ii)}.

{\rm (d)} The pair $(L,H)$ is as in Case {\rm X.$2^{\varepsilon}$}, so that
$H' = {^3\!D}_4(q) \times \SL_2(q)$ and $Z(H) \cap H' = [\gcd( 2, q - 1)]$. 
Moreover, $\chi_0$ is one of two series of irreducible characters with 
$\chi_0(1) = \psi_0(1)(q - \varepsilon)$, where~$\psi_0$ is one of the 
characters of ${^3\!D}_4(q)$ described in~{\rm (b)}. Let us give more details.
\begin{itemize}
\item[{\rm (i)}] We have 
$C_{H^*}( s ) 
\cong {^3\!D}_4(q) \times [(q^3 - \varepsilon)(q+\varepsilon)]$.
Let $\chi_0'$ denote the projection of~$\chi_0$
to the set of uniform functions of~$H$. Then
$$\chi_0' = \varepsilon( - \frac{1}{12}R_{\bT'}^{\bH}( \hat{s} ) 
                        - \frac{1}{6}R_{\bT''}^{\bH}( \hat{s} )
                        + \frac{1}{4}R_{\bT'''}^{\bH}( \hat{s} )),$$
where $(\bT',\bT'',\bT''') = (\bT_{86},\bT_{88},\bT_{101})$ if $\varepsilon = 1$,
and $(\bT',\bT'',\bT''') = (\bT_{85},\bT_{87},\bT_{102})$ if $\varepsilon = -1$.

\item[{\rm (ii)}] We have 
$C_{H^*}( s ) \cong \SL_3^{-\varepsilon}(q) \times [q^6 - 1]$.
Also,
$$\chi_0 = 
\frac{\varepsilon}{3}\left( R_{\bT'}^{\bH}( \hat{s} ) 
- R_{\bT''}^{\bH}( \hat{s} ) \right),$$
with~$\bT'$ and $\bT''$ as in~{\rm (i)}. 
\end{itemize}
\end{lem}
\begin{proof}
Adopt the notation and conventions introduced prior to this lemma. By 
Lemma~\ref{RegularBlocksLemI}, the block~$\bc_0$ is not regular, so 
that~$C^{\circ}_{\bH^*}(s)$ is not a torus.
Let~$\lambda'$ be a unipotent character of~$C_{H^*}(s)$ that corresponds
to~$\chi_0$ under the generalized Jordan decomposition of characters and 
let~$\lambda$ be a unipotent character of~$C^{\circ}_{H^*}(s)$ lying 
below~$\lambda'$.  As~$\bc_0$ has defect group~$D$ and~$\chi_0$ has height~$0$, 
Lemma~\ref{LemmaOnBroueMichelI} implies that
\begin{equation}
\label{DegreeLambda}
|D|\lambda(1)_p = |C^{\circ}_{H^*}(s)|_p.
\end{equation}
If $C^{\circ}_{H^*}(s)$ is solvable, put 
$S := C^{\circ}_{H^*}(s)/Z( C^{\circ}_{H^*}(s) )$ and $M_{S,p} = 1$. In this
case $\lambda(1)_p = 1$ by Lemma~\ref{YetToBeProved}. Otherwise, let~$S$ be a 
non-abelian composition factor of~$C^{\circ}_{H^*}(s)$ and let~$M_{S,p}$ be 
defined by~(\ref{DefineMSp}). Now
$Z( C^{\circ}_{H^*}(s) ) \geq Z^{\circ}( H^* )$, and 
$|Z^{\circ}( H^* )| = |Z^{\circ}( H )|$ by \cite[Proposition~$4.4.5$]{C2}
(recall our notational convention $Z^{\circ}( H ) = Z^{\circ}( \bH )^F$ etc).
It follows that
\begin{equation}
\label{DegreeLambda0}
|D| = \frac{|C^{\circ}_{H^*}(s)|_p}{\lambda(1)_p} \geq 
|Z( C^{\circ}_{H^*}(s) )|_p \frac{|S|_p}{M_{S,p}} \geq
|Z^{\circ}( H )|_p \frac{|S|_p}{M_{S,p}},
\end{equation}
where the first estimate arises from Lemma~\ref{YetToBeProved} 
if~$C^{\circ}_{H^*}(s)$ is non-solvable, and is trivial, otherwise.
Since $|D| = |Z( H )|_p$ by Lemma~\ref{CriteriaForH}(b), we obtain
\begin{equation}
\label{DegreeLambda1}
1 \geq \frac{|Z^{\circ}( H )|_p}{|Z( H )|_p} \cdot 
\frac{|S|_p}{M_{S,p}}.
\end{equation}
Notice that $|Z^{\circ}( H )|_p/|Z( H )|_p = 1$, unless $p = 3$ and
we are in one of the Cases~VIII.$2^{\varepsilon}$ or X.$4^{\varepsilon}$, where
$|Z^{\circ}( H )|_3/|Z( H )|_3 = 1/3$; see Lemma~\ref{NonRegularBlocksPrep}(b).

Suppose first that~$(L,H)$ is not as in one of the Cases V.$1^{\varepsilon}$,
VIII.$1^{\varepsilon}$, X.$1^{\varepsilon}$ or X.$2^{\varepsilon}$. 
Then~$\bH$ is a group of type~$A$. Using the structure of~$H'$ and the structure 
of centralizers of semisimple elements in general linear and unitary groups, we 
get a list of candidates for the non-abelian composition factors 
of~$C_{H^*}^{\circ}( s )$. This list contains the groups 
$\PSL_j^{\varepsilon}( q )$ for 
$3 \leq j \leq 5$, $\PSL_3^{\varepsilon}( q^3 )$ and $\PSL_2( q' )$ with 
$q' \in \{ q, q^2, q^3 \} \setminus \{ 2 \}$ (where we have used the isomorphism 
$\PSL_2(q') \cong \PSU_2(q')$). Also, for $p > 3$, only the groups listed in 
Lemma~\ref{SLSUp5} or $\SL_2(q^2)$ occur. Notice that~$C_{H^*}( s )$ is 
non-solvable if $p > 3$, as then $p \mid q^2 - 1$ and so $q \geq 4$. In 
Case~VIII.$2^{\varepsilon}$, one of the non-abelian simple groups 
$\PSL_3^{\varepsilon}( q^3 )$ or $\PSL_2^{\varepsilon}( q^3 )$ is a composition 
factor of~$C_{H^*}( s )$, so that the latter is non-solvable as well.
By Lemmas~\ref{SLSUp5} and~\ref{SLSUp3}, we have $|S|_p/M_{S,p} \geq p$ if~$S$
is non-solvable. This relation also holds when~$S$ is solvable (and $p = 3$)
by Lemma~\ref{SolvableCentralQuotient}, applied to $C^{\circ}_{\bH^*}( s )$.
Thus~(\ref{DegreeLambda1}) can 
only be satisfied if $p = 3 = |Z( H )|_3/|Z^{\circ}( H )|_3 = |S|_3$ and 
$M_{S,3} = 1$. By what we have said at the end of the previous paragraph, we
are in one of the Cases~VIII.$2^{\varepsilon}$ or X.$4^{\varepsilon}$. In the
former case, we have $|S|_3/M_{S,3} \geq 3^2$ by Lemma~\ref{SLSUp3}, so that
this cannot occur. Hence we are in Case~X.$4^{\varepsilon}$ and 
either~$C_{H^*}( s )$ is solvable or $S \cong \PSL_2( q )$. In any case,
$[C^{\circ}_{\bH^*}( s ),C^{\circ}_{\bH^*}( s )]$ has a unique simple
component, which is of type~$A_1$. Let~$\bT$ be a maximal torus of~$\bH$. The 
tables in~\cite{LL} show that $|T|_3 \geq 3^{a+1}$, with equality only for the 
(unique) torus associated to~$H$ in Table~\ref{AllH}. Now 
$C^{\circ}_{H^*}(s)$ contains maximal tori of distinct isomorphism types. In 
particular,~$C^{\circ}_{H^*}(s)$ contains a maximal torus~$T'$ with 
$|T'|_3 > 3^{a+1}$, contradicting~(\ref{DegreeLambda}).

In the remaining Cases V.$1^{\varepsilon}$, VIII.$1^{\varepsilon}$, 
X.$1^{\varepsilon}$ or X.$2^{\varepsilon}$, the group~$\bH$ is a regular 
subgroup of~$\bG$ and $Z(\bH)$ is connected by 
Lemma~\ref{NonRegularBlocksPrep}(a),(b); in particular, $C_{\bH^*}( s )$ is 
connected. Also, $Z( \bH^* )$ is connected, since~$\bG^*$ has trivial center 
and~$\bH^*$ is a regular subgroup of~$\bG^*$. 
Moreover, $|S|_3 = M_{S,3}$ by~(\ref{DegreeLambda1}). In 
turn,~(\ref{DegreeLambda0}) and the fact that $|D| = |Z( H )|_3 = |Z( H^* )|_3$, 
imply that $|Z(H^*)|_3 = |Z( C_{H^*}(s) )|_3$ and that $\lambda$ is a defect~$0$ 
character of $C_{H^*}(s)/Z(H^*)$. Finally, notice that $C_{H^*}(s)/Z(H^*)$ has 
the same non-abelian composition factors (if any), as 
$C_{H^*/Z(H^*)}( \bar{s} )$, where~$\bar{s}$ is the image of~$s$ 
in~$H^*/Z(H^*)$.

Suppose that~$(L,H)$ is as in Case VIII.$1^{\varepsilon}$. Then 
$H^*/Z(H^*) \cong {^3\!D}_4(q)$ by Lemma~\ref{NonRegularBlocksPrep}(a),(c).
The list of centralizers of semisimple elements of~${^3\!D}_4(q)$ given 
in~\cite[Table~$2.2$]{DeMi} and Lemmas~\ref{SLSUp3},~\ref{TypeBAndD} yield the 
two possibilities described in~(i) and~(ii) for the non-abelian composition 
factors of~$C_{H^*}(s)$.  The analogous argument works in 
Case~X.$2^{\varepsilon}$; here, $H^*/Z(H^*) \cong {^3\!D}_4(q) \times X$, 
where~$X$ is solvable if $q = 2$, and has $\PSL_2(q)$ as its unique non-abelian 
composition factor if $q \neq 2$. If~$(L,H)$ is as in Case V.$1^{\varepsilon}$ 
or X.$1^{\varepsilon}$, then $H^*/Z( H^* )$ has
$\text{\rm P}\Omega_{10}^{\varepsilon}( q )$ as its unique non-abelian 
composition factor. The known description of the centralizers of the orthogonal 
groups of degree~$10$ over~$\mathbb{F}_q$ allows to determine the list of 
possible non-abelian composition factors of $C_{H^*}( s )$. Again, 
Lemmas~\ref{SLSUp3} and~\ref{TypeBAndD} show that among these, only 
$\SL_3^{-\varepsilon}(q)$ has a unipotent defect~$0$ character.

In all cases, the structure of~$C_{H^*}(s)$ follows from this and 
$|Z(H^*)|_3 = |Z( C_{H^*}(s) )|_3$. Moreover, in all cases~$C_{\bH^*}(s)$ is a 
regular subgroup of~$\bH^*$ and thus of~$\bG^*$. In case 
$C_{H^*}( s )/Z( C_{H^*}( s ) ) \cong {^3\!D}_4(q)$, the uniform projection 
of~$\psi_0$ and hence of~$\chi_0$ is given in \cite[p.~$681$]{Spa82}. Otherwise, 
the expansion of~$\chi_0$ as a linear combination of Deligne-Lusztig characters 
follows from \cite[Theorem~$11.4.3$]{DiMi2} and 
\cite[Corollary~$2.4$]{LuSr77}.
\end{proof}

Under the hypotheses of Lemma~\ref{NonRegularBlocksLem}, we have $p = 3$ 
and~$\bH$ is regular in~$\bG$ and in~$\bL$. Let~$\bL^*$ be a group dual to~$\bL$
and assume that $\bH^* \leq \bL^*$. Observe that~$\bL$ is a regular 
subgroup of~$\bG$ except in Case~X, where $\bG = E_8( \bar{\mathbb{F}} )$
and~$\bL$ is semisimple of Dynkin type $A_2 + E_6$ (recall that 
$\bar{\mathbb{F}}$ is an algebraic closure of a finite field of characteristic 
different from~$3$). We claim that~$\bL$ is selfdual in the latter case. Indeed, 
let~$\hat{\bL}$ denote the simply connected covering group of~$\bL$. Then 
$\hat{\bL} =\hat{\bL}_1 \times \hat{\bL}_2$ with $\hat{\bL}_1 \cong
\SL_3( \bar{\mathbb{F}} )$ and $\hat{\bL}_2 \cong 
E_6( \bar{\mathbb{F}} )_{\rm sc}$. In particular, $Z( \hat{\bL} )$ is elementary
abelian of order~$9$. The kernel~$Z$ of the natural epimorphism $\hat{\bL} 
\rightarrow \bL$ has order~$3$ and is neither contained in $Z( \hat{\bL}_1 )$
nor in $Z( \hat{\bL}_2 )$. Thus~$Z$ is one of the other two subgroups~$Z_1, Z_2$
of order~$3$ of $Z( \hat{\bL} )$. As $Z_1$ and $Z_2$ are conjugate by a graph 
automorphism of~$\hat{\bL}$, we obtain $\hat{\bL}/Z_1 \cong \bL \cong 
\hat{\bL}/Z_2$ as algebraic groups. The same reasoning applies to the dual 
group~$\bL^*$, yielding our claim. We obtain a chain of homomorphisms of
algebraic groups
$$\bL^* \rightarrow \bL \hookrightarrow \bG \rightarrow \bG^*,$$
where the first and last maps are isomorphisms, and the middle map is the 
embedding of~$\bL$ into~$\bG$. Clearly, these maps can be chosen to be
$F$-equivariant for either rational type of~$\bL$.

In any case, we obtain $F$-equivariant embeddings $\bH^* \leq \bL^* \leq \bG^*$, 
where~$\bH^*$ is regular in~$\bL^*$ and in~$\bG^*$. We 
may and will now choose the semisimple $3'$-element $s \in H^*$ such that
$\Irr( \bc_0 ) \subseteq \mathcal{E}_3( H, s )$,
$\Irr( \bc ) \subseteq \mathcal{E}_3( L, s )$ and 
$\Irr( \bB ) \subseteq \mathcal{E}_3( G, s )$; see 
{\rm Lemma~\ref{LemmaOnBroueMichelII}}.

\begin{lem}
\label{CentralizerLemII}
Keep the notation and hypotheses of {\rm Lemma~\ref{NonRegularBlocksLem}} 
(recall that this implies $p = 3$) and let $(L,H)$ be one of the pairs appearing 
in statements {\rm (a)--(d)} thereof. Then $C_{\bH^*}( s ) = C_{\bL^*}( s )$ and 
one of the following occurs.

{\rm (a)} We have $C_{\bH^*}( s ) = C_{\bG^*}( s )$.

{\rm (b)} We are in case {\rm (b)(ii)} of {\rm Lemma~\ref{NonRegularBlocksLem}}
and $C^{\circ}_{\bG^*}( s ) = C_{\bH^*}( s )$ with 
$[C_{G^*}( s )\colon\!C_{H^*}( s )] = 2$.

{\rm (c)} We are in case {\rm (b)(ii)} of {\rm Lemma~\ref{NonRegularBlocksLem}}
and 
$$C_{G^*}( s ) \cong 
\SL_3^{-\varepsilon}(q) \times \SL_2(q^3) \times [\phi_{3,-\varepsilon}].$$
 
{\rm (d)} We are in case {\rm (d)(ii)} of {\rm Lemma~\ref{NonRegularBlocksLem}}
and
$$C_{G^*}( s ) \cong \SL_3^{-\varepsilon}(q) \times 
(\SL_2(q^3) \circ_{\eta} [q^3 + \varepsilon]).\eta,$$
with $\eta = \gcd( 2, q - 1 )$.
\end{lem}
\begin{proof}
This proof is similar to the one of 
Proposition~\ref{RegularHBlocksAreRegularGBlocksII}, except that we also have to
take cases with $\varepsilon = 1$ into account. Since $C_{\bH^*}( s )$ is a 
regular subgroup of~$\bG^*$ by Lemma~\ref{NonRegularBlocksLem}, we have 
$C_{\bH^*}( s ) = C_{\bG^*}( s' )$ for some $s' \in Z( C_{H^*}( s ) )$. Now 
$s \in Z( C_{G^*}( s' ) )$, and the tables in~\cite{LL} yield the candidates for 
$C_{G^*}( s )$ and~$C_{\bG^*}( s )$. By Lemma~\ref{LemmaOnBroueMichelI}, the 
group $C_{G^*}(s)$ must contain a unipotent character~$\lambda$ with
\begin{equation}
\label{DegreeMu}
|D| \lambda(1)_3 = |C_{G^*}(s)|_3.
\end{equation}
Assume in the following that $C_{H^*}( s ) \lneq C_{G^*}( s )$. Using
Lemmas~\ref{YetToBeProved},~\ref{SLSUp3} and~\ref{TypeBAndD}, one checks that in 
case of~(b)(i), the only candidate for $C_{G^*}( s )$ is~$L^*$, which does not 
satisfy~(\ref{DegreeMu}). In case of~(b)(ii), and~(d)(ii), the only candidates 
for~$C_{G^*}( s )$ satisfying~(\ref{DegreeMu}) have structures as given in~(b)
and~(c), respectively~(d). Additional arguments are required to rule out three
candidates in cases~(b)(ii) and~(d)(ii). Two of these arise from the possibility 
that~$s$ is conjugate in~$G^*$ to an element $s' \in H^*$ such that 
$C_{G^*}( s' ) = C_{H^*}( s' )$ with~$C_{H^*}( s' )$ as in case~(b)(i), 
respectively~(d)(i). Then $C_{G^*}( s )$ clearly satisfies~(\ref{DegreeMu}). 
Since $Z( H^* ) \leq Z( C_{H^*}( s ) )$ and $C_{H^*} ( s ) \lneq H^*$, we see
that~$|s|$ must be divisible by a prime dividing $\phi_{3,-\varepsilon}$ in
cases~(b)(ii) and~(d)(ii). If~$C_{H^*}( s' )$ is as in~(b)(i) or~(d)(i), then
$\gcd( |Z( C_{H^*}( s' ) )|, \phi_{3,-\varepsilon} ) = 1$, so that this 
possibility does not occur.
The third candidate is $C_{G^*}( s ) = 
{^3\!D}_4(q) \times \SL_3^{-\varepsilon}(q) \times [\phi_{3,-\varepsilon}]$.
Taking the unipotent character of degree $q^3\phi_{1,\varepsilon}^2\phi_{12}/2$
of ${^3\!D}_4(q)$ and the unipotent $3$-defect~$0$ character of degree 
$q(q+\varepsilon)$ of $\SL_3^{-\varepsilon}(q)$, we obtain a unipotent character 
of~$C_{G^*}( s )$ satisfying~(\ref{DegreeMu}) if $a = 1$. In this 
case,~$C_{\bG^*}( s )$ is a regular subgroup of~$\bG^*$, so that there is a 
defect group preserving Morita equivalence between~$\bB$ and a unipotent block 
of~$C_{G^*}( s )$; see \cite[Theorem~$7.7$]{BoDaRo}. However, ${^3\!D}_4(q)$ 
does not have a unipotent cyclic $3$-block of positive defect; see~\cite{Ge91}.

Analogous arguments work in cases~(a),~(c) and~(d)(i) of 
Lemma~\ref{NonRegularBlocksLem}. In case~(c), the candidates corresponding to
Row~$7$ of Table~\ref{Exceptions} and their analogues for $\varepsilon = 1$ are
ruled out as in Proposition~\ref{RegularHBlocksAreRegularGBlocksII} with 
\cite[Theorem~$7.7$]{BoDaRo} and~\cite{En00}. We omit further details. 

To show that $C_{\bH^*}( s ) = C_{\bL^*}( s )$, it suffices to assume that
$C_{\bH^*}( s ) \lneq C_{\bG^*}( s )$, so that one of~(b),~(c), or~(d) occurs. 
We claim that $C_{\bG^*}( s ) \not\leq \bL^*$ under this hypothesis. Suppose 
that $C_{\bG^*}( s ) \leq \bL^*$, so that $C_{\bG^*}( s ) = C_{\bL^*}( s )$. In 
case of (b)(ii) of Lemma~\ref{NonRegularBlocksLem}, the group~$\bL$ is regular 
in~$\bG$, so that we have $\bH^* \leq \bL^* \leq \bG^*$ by our choice. Since~$s$ 
is a $3'$-element, $C_{\bL^*}( s )$ is connected, hence so is $C_{\bG^*}( s )$, 
contradicting~(b). In case of~(c), the group $C_{\bG^*}( s )$ contains three 
maximal tori which do not fuse into~$\bL^*$, again a contradiction. In case 
of~(d), the group $C_{\bG^*}( s )$ contains a maximal torus with structure
$$[q + \varepsilon]^2 \times [q^3 + \varepsilon]^2.$$
However,~$\bL^*$ does not contain a maximal torus with this structure. 
We have thus proved our claim. It follows that 
$C_{\bL^*}( s ) = C_{\bG^*}( s ) \cap \bL^* \lneq C_{\bG^*}( s )$, which implies
$C_{\bL^*}( s ) = C_{\bH^*}( s )$ by what we have already proved.
\end{proof}

The fact that $C_{\bH^*}( s ) = C_{\bL^*}( s )$ exhibited in 
Lemma~\ref{CentralizerLemII}, allows us to determine the sign of the 
non-exceptional character of~$\bc$ at a generator of~$D$.

\begin{lem}
\label{SignsInNonRegularBlocksLem}
Let $(L,H,\bc_0)$ be one of the instances appearing in the conclusions of
{\rm Lemma~\ref{NonRegularBlocksLem}(a)--(d)}. Let~$\chi$ denote the 
non-exceptional character of~$\bc$. 
Then $\chi = \varepsilon_{\bL}\varepsilon_{\bH} R_{\bH}^{\bL}( \chi_0 )$, 
where~$\chi_0$ is the non-exceptional character of~$\bc_0$. 

Moreover, 
$\sigma_{\chi}(t') = \varepsilon_{\bL}\varepsilon_{\bH}$ for any 
element $t' \in D$ with $C_{\bL}( t' ) = \bH$.
\end{lem}
\begin{proof}
Adopt the notation of Lemma~\ref{NonRegularBlocksLem}. First note that 
$$\psi := \varepsilon_{\bL}\varepsilon_{\bH}R_{\bH}^{\bL}( \chi_0 )$$ 
is an irreducible character of~$L$, as $\chi_0 \in \mathcal{E}( H, s )$ and
$C_{\bL^*}( s ) \leq \bH^*$; see 
\cite[Theorem~$11.4.3$]{DiMi2}. Moreover, $\psi \in \Irr( \bc ) \cap 
\mathcal{E}( L, s )$ (for example by \cite[Theorem~$7.7$]{BoDaRo}). As~$s$ is a 
$3'$-element,~$\psi$ is $3$-rational. Indeed, the group~$\mathcal{G}$ introduced 
just before \cite[Lemma~$2.3.4$]{HL25} (for $p = 3$) stabilizes the set 
$\mathcal{E}( L, s )$ by \cite[Proposition~$3.3.15$]{GeMa}. Since 
$C_{\bL^*}( s ) = C_{\bH^*}( s )$ is connected by 
Lemma~\ref{NonRegularBlocksLem}, the elements of $\mathcal{E}( L, s )$ are in 
bijection with the unipotent characters of~$C_{L^*}( s )$. By inspection, these 
are of pairwise distinct degrees, and hence the same holds for the elements of 
$\mathcal{E}( L, s )$. It follows that~$\psi$ is $3$-rational. Then 
\cite[Lemma~$2.3.4$]{HL25} shows that $\psi = \chi$, yielding our first 
assertion.

Let~$\chi'_0$ and~$\chi'$ denote the uniform projections of~$\chi_0$,
respectively~$\chi$. By Lemma~\ref{NonRegularBlocksLem}, among the $F$-stable
maximal tori of~$\bH$ associated to~$\bH$ in Table~\ref{AllH}, there are 
$\bS_1, \ldots , \bS_m$, and rational numbers $c_1, \ldots , c_m$ such that
\begin{equation}
\label{ExpansionOfChi0}
\chi'_0 = \sum_{i=1}^m c_i R_{\bS_i}^{\bH}( \hat{s} ).
\end{equation}
Then
\begin{equation}
\label{ValueOfChi}
\chi' = \varepsilon_{\bL}\varepsilon_{\bH}R_{\bH}^{\bL}( \chi'_0 )
= \varepsilon_{\bL}\varepsilon_{\bH}\sum_{i=1}^m c_i R_{\bS_i}^{\bL}( \hat{s} ).
\end{equation}

Let $t' \in D$ be an element with $C_{\bL}( t' ) = \bH$. 
By Lemma~\ref{Sylow3SubgroupsofToriOfL} and Table~\ref{AllH}, the defect 
group~$D$ is a Sylow $3$-subgroup of~$\bS_i$ for $i = 1, \ldots , m$. We may 
thus apply \cite[Lemma~$2.5.8$]{HL25} to obtain 
\begin{equation}
\label{ValueofRSiL}
R_{\bS_i}^{\bL}( \hat{s} )(t') = 
\varepsilon_{\bS_i}\varepsilon_{\bH}\frac{|N_{L}( \bH )|}{|S_i||H|_r}
\end{equation}
for each $i = 1, \ldots , m$ (recall that~$r$ is the defining characteristic 
of~$\bG$). 
From~(\ref{ValueOfChi}) and~(\ref{ValueofRSiL}) we conclude that
$$\chi(t') = \chi'(t') = \varepsilon_{\bL}\varepsilon_{\bH}\frac{|N_{L}( \bH )|}{|H|}
\sum_{i=1}^m c_i \varepsilon_{\bS_i}\varepsilon_{\bH} \frac{|H|_{r'}}{|S_i|}.$$
By the degree formula \cite[Theorem~$7.5.1$]{C2} and~(\ref{ExpansionOfChi0}),
we find that
$$\sum_{i=1}^m c_i \varepsilon_{\bS_i}\varepsilon_{\bH} \frac{|H|_{r'}}{|S_i|} 
= \chi_0(1).$$
We conclude that
$$\chi(t') = \varepsilon_{\bL}\varepsilon_{\bH}\chi_0(1)|N_{L}( \bH )|/|H|.$$
Thus $\sigma_{\chi}( t' ) = \varepsilon_{\bL}\varepsilon_{\bH}$ as claimed.
\end{proof}

We can now determine the non-regular blocks~$\bc$ with $W( \bc ) \not\cong k$.

\begin{cor}
\label{NonRegularBlocksCor}
Let $(L,H,\bc_0)$ be one of the instances appearing in the conclusions of
{\rm Lemma~\ref{NonRegularBlocksLem}}. 
If $(L,H)$ is not as in {\rm Case V}.$1^{\varepsilon}$, assume that 
$W( \bc' ) \cong k$ in the notation of {\rm Proposition~\ref{AllLII}}. Then 
$W( \bc ) \cong k$, except if $\varepsilon = -1$ and we are in 
{\rm Case~X}.$1^-$, where $W( \bc ) = W_D( \{ a \} )$.
\end{cor}
\begin{proof}
Adopt the notation of Lemma~\ref{SignsInNonRegularBlocksLem}.

If $(G,L,H)$ is as in Case V, we have $C_{\bL}( t' ) = \bH$ for all $t' \in D$ 
with $|t'| > 3$; see Lemma~\ref{CentralizersOfDInCaseV}. 
By Lemma~\ref{SignsInNonRegularBlocksLem}, the sign of~$\chi( t' )$ for all 
such~$t'$ is given by $\varepsilon_{\bL}\varepsilon_{\bH}$. Since 
$\varepsilon_{\bL}\varepsilon_{\bH} = 1$ by Table~\ref{AllH}, we obtain 
$W( \bc ) \cong k$. 

Now assume that $(G,L,H)$ is not as in Case V, and let~$t$ be a generator 
of~$D$. By Lemma~\ref{SignsInNonRegularBlocksLem}, we have
$\sigma_{\chi}( t ) = \varepsilon_{\bL} \varepsilon_{\bH}$. Table~\ref{AllH}
shows that $\sigma_{\chi}( t ) = 1$, except in Case~X.$1^-$. The hypothesis
$W( \bc' ) \cong k$ and Lemma \ref{CentralProducts}(c) yield our assertions.
\end{proof}

\addtocounter{subsection}{4}
\subsection{The remaining cases}
\label{TheExceptionalCases}
We finally treat the Cases~VII and~X in the situation where 
$W( \bc' ) \not\cong k$ in the notation of Proposition \ref{AllLII}.

\addtocounter{thm}{1}
\begin{cor}
\label{CaseXSpecial}
Suppose that $(G,L)$ is as in Case~{\rm VII} or~{\rm X} of 
{\rm Table~\ref{D1Centralizers}}. Under 
the hypotheses of {\rm Proposition~\ref{AllLII}}, assume that 
$W( \bc' ) \not\cong k$, where~$\bc'$ is the block of~$L'$ covered by~$\bc$.

Then $|D| = 3^{a+1}$ with $a \geq 2$ and $\varepsilon = -1$, we are in one of
the {\rm Cases VII.$1^-$} or {\rm X.$3^-$}, and $W( \bc ) = W_D(\{ 1, a \})$.
Moreover,~$\bc$ is strictly regular with respect to the torus associated to
$(G,L,H)$ in {\rm Table~\ref{AllH}}.
\end{cor}
\begin{proof}
By Proposition~\ref{AllLII} we have $|D| = 3^{a+1}$, and~$D$ is contained in
one of the maximal tori listed in Table~\ref{AllH}. Moreover, $a \geq 2$
and $W( \bc' ) = W( \bc_2 ) \not\cong k$, where~$\bc_2$ is a block of~$L_2$
with defect group $D \cap L'$. Here,~$L_2$ is as in 
Lemma~\ref{ListOfLs}(c)(iii). Thus $L_2 = \SL_6^{\varepsilon}(q)$ in 
Case~VII, and $L_2 = E_6^{\varepsilon}(q)_{\rm sc}$ in Case~X. In the latter
case,~$\bc_2$ is a block as in Case~V of Table~\ref{D1Centralizers}. By 
\cite[Corollary $3.32$]{HL26}, Corollary~\ref{NonRegularBlocksCor} and
Proposition~\ref{RegularBlocksCor}(a), the 
condition $W( \bc_2 ) \not\cong k$ implies that $\varepsilon = -1$, that~$\bc_2$ 
is strictly regular and that $W( \bc_2 ) \cong W_{D \cap L'}( \{ 1 \} )$.
Let~$\chi$ denote the non-exceptional character of~$\bc$ and let~$t$ be a 
generator of~$D$.  Then $t^p \in D \cap L'$, and hence 
$\sigma_{\chi}( t^p ) = -1$. Lemma~\ref{CentralProducts}(c) implies that 
$W( \bc ) = W_D( \{ 1 \} )$ if $\sigma_{\chi}( t ) = -1$, and 
$W( \bc ) = W_D( \{ 1, a \} )$, otherwise.

Suppose first that we are in Case VII. By \cite[Corollary $3.32$(b)]{HL26}, the 
block~$\bc_2$ is a strictly regular block of $\SU_6( q )$ with respect to a 
maximal torus $T_{(5,1)}$. In particular, $D \cap L'$ is contained in a torus of 
order $\phi_2\phi_{10}$.  An inspection of Table~\ref{AllH} shows that we are in 
Case VII.$1^-$. Suppose now that we are in Case~X. Then~$\bc_2$ is as in 
Case~V.$2^-$ and is strictly regular; see Corollary~\ref{NonRegularBlocksCor}
and Proposition~\ref{RegularBlocksCor}(a). Thus $D \cap L'$ is contained in a cyclic torus
of order $\phi_1\phi_2\phi_{10}$ by Table~\ref{AllH}. Inspecting this table
once more, we find that we are in Case~X.$3^-$. In either case,~$\bc$ is a 
strictly regular block by Lemmas~\ref{RegularBlocksLemI}
and~\ref{NonRegularBlocksLem}. It follows that
$\sigma_{\chi}(t) = \varepsilon_{\bL}\varepsilon_{\bH} = 1$
and so $W( \bc ) = W_D( \{ 1, a \} )$.
\end{proof}

The proof of Theorem~\ref{MainTheoremA}(a) is established by 
Propositions~\ref{AllLI},~\ref{RegularBlocksCor},
\ref{RegularHBlocksAreRegularGBlocksII}, Lemma~\ref{CentralizerLemII}, and 
Corollary~\ref{CaseXSpecial}. The proof of Theorem~\ref{MainTheoremA}(b) follows 
from Corollary~\ref{NonRegularBlocksCor} and \cite[Theorem~$7.7$]{BoDaRo}.

\section{The proof of Theorem~\ref{MainTheoremB}}
\label{QuotientGroupCase}
In this section we assume that $p = 3$ and that $3 \mid q - \varepsilon$ with
$\varepsilon \in \{ -1, 1 \}$. Then $G := E_6^\varepsilon(q)_{\rm sc}$ has a
center of order~$3$, and we treat the case of non-cyclic blocks of~$G$ 
covering cyclic blocks of $G/Z(G)$. Once more 
we make use of the tables of L{\"u}beck~\cite{LL,LL3}. We will also use the 
notation of Lemma~\ref{NonRegularBlocksLem}, but the conventions of 
Hypothesis~\ref{NotaHypo} will no longer be in use. The following proposition
includes Theorem~\ref{MainTheoremB}.

\begin{prop}
\label{E6qModZ}
Let $G = E_6^\varepsilon(q)_{\rm sc}$ and put $Z := Z(G)$. Write 
$\bar{G} := G/Z$, and let $\bar{\ } : G \rightarrow \bar{G}$
denote the canonical epimorphism.

Let $\bar{\bB}$ denote a $3$-block of~$\bar{G}$ with a non-trivial cyclic defect 
group. Let~${\bB}$ be the unique block of~$G$ dominating $\bar{\bB}$ and let~${D}$
be a defect group of~${\bB}$. Then $Z \leq D$ and $\bar{D} = {D}/Z$ is a defect
group of~$\bar{\bB}$. Suppose that~${D}$ is non-cyclic.

Then $W(\bar{\bB}) \cong k$, unless $q \geq 4$, $a = 1$, $|\bar{D}| = 9$, 
$[C_G(D),C_G(D)] \cong \SL_2( q ) \times \SL_2(q)$ and $Z( C_G( D ) ) \cong
[\phi_{1,\varepsilon}] \times [\phi_{1,\varepsilon}\phi_{3,\varepsilon}]$.
(These conditions determine $C_G(D)$ up to conjugacy in~$G$). In the latter 
case, $W( \bar{\bB} ) = W_{\bar{D}}( \{ 1 \} )$.
\end{prop}
\begin{proof}
By hypothesis,~${D}$ is non-cyclic but~${D}/Z$ is cyclic. Hence $r({D}) = 2$ by 
\cite[Lemma~$2.1$(a)]{HL26}.
Also,~${D}$ is abelian, as ${D}/Z$ is cyclic. 
Since~$D$ is a defect group, it is a radical $3$-subgroup of~$G$. We thus have 
to identify the abelian $2$-generator radical $3$-subgroups~$R$ of~$G$ with 
cyclic central quotient from \cite[Tables~$3$,~$4$]{ADH18}. This can be done 
with \cite[Lemma~$2.1$]{HL26}
in conjunction with 
\cite[Subsection~$2.2$]{ADH18}. We find that, up to conjugacy,~${R}$ is one of 
$R_1$, $R_2$, $R_{51}$, $R_{52}$, $R_{54}$, $R_{93}$ or $R_{100}$. The radical 
subgroups $R_1$ and $R_{93}$ occur for an arbitrary $a \geq 1$, whereas $R_{2}$ 
and $R_{54}$ only occur for $a \geq 2$, and $R_{51}$, $R_{52}$ and $R_{100}$ 
only for $a = 1$. (Notice that $R_{100}$ is defined for all~$a$, but $R_{100}/Z$ 
is only cyclic for $a = 1$). We will subsume the case~$R_{52}$, where $a = 1$, 
under the case~$R_{54}$, by extending the latter to also include $a = 1$. (Thus 
our $R_{54}$ for $a = 1$ equals $R_{52}$ of~\cite{ADH18}.) For 
each possible~$R$, we assume that~$D$ is conjugate to~$R$ in~$G$, and we put 
$\bH := C_{\bG} ( D )$. The structure of the groups~$C_G( R )$ is given
in \cite[Tables~$3$,~$4$]{ADH18}.

Suppose that~$D$ is conjugate to~$R_{2}$. Then $|D| = 3^{a+1}$ and~$H$ is 
conjugate to a standard Levi subgroup of~$G$ corresponding to the subset 
$\{ 1,2,3,5,6 \}$ of nodes of the Dynkin diagram of~$\bG$ (in its usual 
labelling). In particular, the Sylow $3$-subgroup of~$T$ has order at least
$3^{a+2}$ for every $F$-stable maximal torus~$\bT$ of~$\bH$. (This follows, 
e.g.\ from \cite[Subsection~$1.1.13$ and Proposition~$1.4.13$(c)]{GeMa}.)
We claim that~$H$ does not have a $3$-block with a central defect group. To see 
this, suppose that~$\bc_0$ is such a block. As~$\bc_0$ dominates a cyclic block 
of~$\bar{H}$, the elements of $\Irr( \bc_0 )$ have height~$0$. Let $s \in H^*$ 
be a semisimple $3'$-element such that $\Irr( \bc_0 ) \subseteq 
\mathcal{E}_3( H, s )$, and let $\chi_0 \in \Irr( \bc_0 ) \cap 
\mathcal{E}( H, s )$. Let $\lambda'$ be a unipotent character of~$C_{H^*}(s)$ 
which corresponds to~$\chi_0$ via Lusztig's generalized Jordan decomposition of 
characters, and let $\lambda$ denote a unipotent character 
of~$C^{\circ}_{H^*}(s)$ lying below~$\lambda'$. By the structure of~$H$, the 
non-abelian composition factors of~$C^{\circ}_{H^*}(s)$ are among the groups 
$\PSL_2^{\varepsilon}(q)$, $\PSL_3^{\varepsilon}(q)$. By Lemma~\ref{SLSUp3},
no unipotent character of such a group has degree divisible by~$3$. The 
considerations in Subsection~\ref{UnipotentCharacters} now imply that 
$\lambda(1)_3 = 1$. As every maximal torus~$T$ of~$H$ has a Sylow $3$-subgroup of
order at least $3^{a+2}$, this contradicts Corollary~\ref{CentralDefectCor}. In 
particular,~$R_2$ does not occur as a defect group of a $3$-block of~$G$. 

Suppose now that~$D$ is conjugate to one of~$R_1$,~$R_{51}$, $R_{54}$, $R_{93}$ 
or~$R_{100}$. If~${D}$ is conjugate to one of~$R_1$ or~$R_{100}$, then 
$|\bar{D}| = 3$. If~$D$ is conjugate to~$R_{93}$, then $|\bar{D}| = 3^a$. In the 
other two cases, $|\bar{D}| = 3^{a+1}$ (recall that $a = 1$ if~${D}$ is 
conjugate to~$R_{51}$). In particular, $|\bar{D}| \in \{ 3, 3^a, 3^{a + 1} \}$.

If $|\bar{D}| = 3$, then $W( \bar{\bB} ) \cong k$. 
Suppose next that~$D$ is conjugate to~$R_{93}$. Then~$H$ is a Levi subgroup
of type~$A_5$ of~$G$, which is easily located in~\cite{LL}. These tables prove
that $C_G( t ) = H$ for every element $t \in D \setminus Z$. 
Hence $H = C_G( t ) = C_G( \langle t, Z \rangle ) 
\leq N_G( \langle t, Z \rangle ) \leq N_G( C_G( \langle t, Z \rangle ) ) = 
N_G( H )$, and thus 
$$N_G( \langle t, Z \rangle )/C_G( \langle t, Z \rangle ) \leq N_G(H)/H$$ 
for all $t \in D \setminus Z$. As~$N_G(H)/H$ has order~$2$ by 
\cite[Table~$4$]{ADH18}, \cite[Lemma~$2.2$]{HL26} implies that
$C_{\bar{G}}( \bar{t} ) = \bar{H} = C_{\bar{G}}( \bar{D} )$ for every 
$t \in D \setminus Z$. It follows that $W( \bar{\bB} ) \cong k$ in this case; 
see \cite[Lemma~$3.6$]{HL24}.

Now assume that~$D$ is conjugate to one of~$R_{51}$ or $R_{54}$. 
Let~$E$ denote the unique elementary abelian 
$3$-subgroup of~$D$ of order~$9$ (see~\cite[Table~$3$]{ADH18}) and put 
$\bL := C_{\bG}( E )$. Notice that~$E$ is conjugate to~$R_1$ and thus~$\bL$ 
has three components of type~$A_2$. In particular, 
$\varepsilon_{\bL} = \varepsilon$. It is easy to 
locate $H = C_G( D )$ in the tables~\cite{LL} of L{\"u}beck, given the 
information contained in \cite[Table~$3$]{ADH18}. It turns out that $\bH$ is a 
regular subgroup of~$\bG$, and thus also of~$\bL$, and that $Z( \bH )$ is 
connected. Moreover, there is a 
unique $F$-stable maximal torus~$\bT$ of~$\bH$, up to conjugacy in~$H$, such 
that~$D$ is a Sylow $3$-subgroup of~$T$. The corresponding information is 
collected in Table~\ref{AllH} under Case~$\overline{\text{\rm V}}$. 
Here, the rows $\overline{\text{\rm V}}.1^\pm$ describe the case when~$D$ is 
conjugate to~$R_{51}$; this only occurs for $a = 1$ and $q \geq 4$
by~\cite[Table~$3$]{ADH18}. In the other two rows, labelled by 
$\overline{\text{\rm V}}.2^\pm$, the defect group~$D$ is conjugate to~$R_{54}$, 
with no conditions on~$a$ and~$q$.

Notice that $\bar{E}$ is the unique subgroup of~$\bar{D}$ of order~$3$. In
particular, $N_G( D ) \leq N_G( E )$ by \cite[Lemma~$2.2$(a)]{HL24} (the latter
also follows from \cite[Table~$3$]{ADH18}), so that
$N_{\bar{G}}( \bar{D} ) \leq N_{\bar{G}}( \bar{E} )$. As $L = C_G( E ) 
\unlhd N_G( E )$, we have $\bar{L} \unlhd N_{\bar{G}}( \bar{E} )$.
Let~$\bar{\bb}$ denote the Brauer correspondent of~$\bar{\bB}$ in 
$N_{\bar{G}}( \bar{E} )$, and let~$\bar{\bc}$ be a block of~$\bar{L}$ covered 
by~$\bar{\bb}$. The defect group~$\bar{D}$ of~$\bar{\bb}$ is contained 
in~$\bar{L}$. Hence $W( \bar{\bb} ) \cong W( \bar{\bc} )$ by 
\cite[Corollary~$4.4$]{HL24}. As $W( \bar{\bB} ) \cong W( \bar{\bb} )$, it 
suffices to compute $W( \bar{\bc} )$.

Let~$\bb$ and $\bc$ denote the unique blocks of~$N_G( E )$, respectively~$L$,
dominating~$\bar{\bb}$, respectively~$\bar{\bc}$. Then~$\bb$ is the Brauer
correspondent of~$\bB$ by \cite[Lemma~$2.4.1$]{HL25}.
Also,~$\bb$ covers~$\bc$. 
Let~$\bc_0$ denote the block of $H = C_G( D )$ such that $(D,\bc_0)$ is a 
maximal $\bB$-Brauer pair and $(E,\bc) \leq (D,\bc_0)$ as $\bB$-Brauer pairs.
Let~$\chi_0$ denote the canonical character of~$\bc_0$; then~$\chi_0$ is of
height~$0$ and has~$D$ in its kernel. Embed~$\bH^*$ as a regular subgroup 
in~$\bL^*$.  Let $s \in H^*$ be semisimple with 
$\chi_0 \in \mathcal{E}( H, s )$. As $Z( \bH )$ is connected, $C_{\bH^*}( s )$ 
is connected. It is now easy to check, using the tables in~\cite{LL} and 
Lemma~\ref{LemmaOnBroueMichelI}, that $C_{\bH^*}( s )$ is a maximal 
torus~$\bT^*$, dual to~$\bT$. In particular, 
$\chi_0 = \varepsilon_{\bT}\varepsilon_{\bH} R_{\bT}^{\bH}( \hat{s} )$. As~$D$
is a Sylow $3$-subgroup of~$T$ and~$D$ is in the kernel of~$\chi_0$, it follows
that~$s$ is a $3'$-element. Hence~$\bc_0$ is a strictly regular block with 
respect to~$T$.

Let $t \in D$ be an inverse image of a generator of~$\bar{D}$. Then 
$|t| = 3^{a+1}$ by the structure of~$D$ given in \cite[Table~$3$]{ADH18}. In 
particular, $Z \not\leq \langle t \rangle$ and $D = \langle t \rangle \times Z$.
Now $N_L( H )/H \cong \overline{N_L(H)}/\bar{H} \cong 
N_{\bar{L}}( \bar{H} )/\bar{H}$, and the latter is a $p$-group by 
Lemma~\ref{CentralProducts}(a). Lemma~\ref{RegularBlocksLem} now implies 
that~$\bc$ is strictly regular with respect to~$\bT$.
In particular, 
$\chi := \varepsilon_{\bT}\varepsilon_{\bL} R_{\bT}^{\bL}( \hat{s} ) \in 
\Irr( \bc )$.
Since~$s$ is a $3'$-element,~$\chi$ is $3$-rational by 
\cite[Lemma~$2.5.18$]{HL25}. In turn, the deflation~$\bar{\chi}$ of~$\chi$ is 
the canonical character of~$\bar{\bc}$ by \cite[Lemma~$2.3.4$]{HL25}.

Recall that $t \in D$ is an inverse image of a generator~$\bar{t}$ of~$\bar{D}$,
and that $|t| = 3^{a+1}$. Thus $\chi( t^j ) = \bar{\chi}( \bar{t}^j )$ for all 
$j \in \mathbb{Z}$. Then \cite[Lemma~$2.5.7$]{HL25} implies that 
$\sigma_{\chi}^{[a+1]}( t ) = \omega_{\bL}^{[a+1]}( t )$. By definition,
$C_{\bG}( D ) = \bH$ and $C_{\bG}( E ) = \bL$. Assume that $a \geq 2$ and let
$E' := \langle t^3 \rangle \times Z$. Then~$D$ and~$E'$ are conjugate 
to~$R_{54}$ and to~$R_2$, respectively; see \cite[Case $(3.2)$]{ADH18}. Put 
$\bH'' := C_{\bG}( E' )$. Then $\varepsilon_{\bH''} = \varepsilon_{\bH}$
by~\cite[Table~$3$]{ADH18}. Also, the structure of~$\bL$ and 
$C_{\bG}( E' ) \leq \bL$ imply that $C_{\bG}( E'' ) = C_{\bG}( E' )$ 
for all $E \lneq E'' \leq E'$.

Our assertions follow from \cite[Lemma~$2.3.2$, Remark~$2.3.3$, 
Lem\-ma $2.5.7$]{HL25} and Table~\ref{AllH}.
\end{proof}

\section*{Acknowledgements}

The authors thank Olivier Dudas, Meinolf Geck, Radha Kessar, 
Burkhard K{\"u}ls\-ham\-mer,
Markus Linckelmann, Frank L{\"u}beck,
Klaus Lux, Gunter Malle and Jay Taylor for innumerable invaluable discussions
and elaborate explanations on various aspects of this work.


\bigskip
\bigskip

{\small
\noindent\textsc{Lehrstuhl f\"ur Algebra und Zahlentheorie, RWTH Aachen University,
52056 Aach\-en, Germany}

\noindent\textit{Email address: }\texttt{G.H.: gerhard.hiss@math.rwth-aachen.de}

Caroline Lassueur,
\noindent\textsc{RPTU Kaiserslautern-Land\-au, Fachbereich Mathematik,
67653 Kaiserslautern, Germany and Leibniz Universit\"at Hannover,
Institut f\"ur Algebra, Zahlentheorie und Diskrete Mathematik,
Welfengarten 1, 30167 Hannover, Germany.}

\noindent\textit{Email address: }\texttt{C.L.: lassueur@mathematik.uni-kl.de}
}

\newpage



\appendix

\section{The table of defect group centralizers} 
\label{TableOfDefectGroupCentralizers}
In this appendix we give the table referred to in Subsection~\ref{Outline}, and
extend the notation introduced in Subsection~\ref{HowTo}.

The Case column refers to the pairs $(L,H)$ up to conjugacy in~$G$.
These are enumerated by a label consisting of two parts, separated by a 
period. The first part is a roman number, which agrees with the number
associated to~$L$ in Table~\ref{D1Centralizers}. The second part of the label
is of the form $i^{\pm}$ for an integer $i \in \{ 1, \dots , 4 \}$, which
numbers the different $G$-conjugacy classes of the groups~$H$. The
superscripts $+$ and $-$ refer to the cases $\varepsilon = 1$ and
$\varepsilon = -1$, respectively. For each $G$-conjugacy class of maximal
tori of~$H$, there is one row under the label for $(L,H)$. Notice that
$p = 3$, unless $(L,H)$ is as in Case~XI.$i^{\varepsilon}$, $i = 1, 2$,
where $p = 5$.

In addition to the label~$c_{\bT}$ of a maximal torus~$\bT$ we also give,
under the heading~$n_{\bT}$, the Chevie (see \cite{chevie}) number of the 
$F$-conjugacy class of the Weyl group of~$\bG$ labelling~$\bT$; these numbers 
agree with the numbers in \cite{LL}. The column with caption~$T$ displays the
structure of the torus as a direct product of cyclic groups.
The same conventions are used to describe the structure of $Z(H)$, which can
be determined from the information given in~\cite{LL}.

The next column, headed~$H'$, gives the structure of the finite group 
$H' := [\bH,\bH]^F$ in usual notation. Unless~$q$ is very small, we have 
$H' = [H,H]$, the derived subgroup of~$H$. 
The structure of $[\bH,\bH]^F$ can be derived from the information collected 
in~\cite{LL}. If~$\bH$ is a regular subgroup of~$\bG$, then $[\bH,\bH]$, and
thus each of its simple components, are simply connected by 
\cite[Proposition~$12.14$]{MaTe}. In Case~VIII.$2^{\varepsilon}$, we have
$|Z(H)| = 3\phi_1$, and hence $Z( H ) \cap H' \neq \{ 1 \}$, which implies
that $H' = \SL_3( q^3 )$ by~\cite{LL}. The same argument shows that 
$\SL_3( q^3 )$ is a subgroup of~$H'$ in Case~X.$4^{\varepsilon}$. Moreover,
the component of~$[\bH,\bH]$ of type~$A_1$ in this case lies in a Levi subgroup 
of~$\bG$, and thus is simply connected. By Lemma~\ref{NonRegularBlocksPrep}, 
this yields the entries of Table~\ref{AllH} in column~$H'$, except for 
the central products in Cases~VII.$i^{\varepsilon}$ with 
$i = 2, 3$ and $q$ odd. Notice that here, the central element of order~$2$
of~$G$ lies in each of the two factors of~$H'$, so their centers of order~$2$
are amalgamated.
The last two columns of the table are self-explanatory.

As in Table~\ref{ResultsI}, an entry in a column extends 
its value to all rows below it, until the occurrence of another entry or a 
horizontal rule.

{\footnotesize
\hspace*{-2.00cm}
\begin{table}
\caption{\label{AllH} Centralizers of defect groups ($\eta = \gcd( 2, q - 1 )$)}
$$
\renewcommand{\arraystretch}{1.2}
\begin{array}{rrccccrr}\\ \hline\hline
\multicolumn{1}{c}{\text{\rm Case}} & n_{\bT} & c_{\bT} & T & Z(H) & H' &
\varepsilon_{\bL} & \varepsilon_{\bH} \\ \hline\hline
\text{\rm I.}1^+ & 4 & \tilde{A}_2+A_1 & [\phi_1\phi_2\phi_3] & [\phi_1\phi_3] & \SL_2(q) & 1 & 1 \\
  1^-  & 1 & C_3 & [\phi_1\phi_2\phi_6] & [\phi_2\phi_6] &  & -1 & -1 \\ \hline
\text{\rm III.}1^+ & 14 & \tilde{A}_2+A_1 & [\phi_1\phi_2\phi_3] & [\phi_1\phi_3] & \SL_2(q) & 1 & 1 \\
  2^+  & 19 & A_2 + \tilde{A}_1 & & & & & \\ 
  1^-  & 15 & C_3 & [\phi_1\phi_2\phi_6] & [\phi_2\phi_6] &  & 1 & -1 \\
  2^-  & 20 & B_3 & & & & & \\ \hline
\text{\rm V.}1^+ & 18 & A_3 + 2A_1 & [\phi_2]^2 \times [\phi_1\phi_2\phi_4] & [\phi_1] & 
                    \Spin_{10}^+(q) & 1 & 1 \\
                 & 23 & D_5 & [\phi_1\phi_2\phi_8] & \\
                 & 25 & D_5(a_1) & [\phi_1\phi_2\phi_4\phi_6] & \\
             2^+ & 24 & A_4 + A_1 & [\phi_1\phi_2\phi_5] & & \SL_5(q) \times \SL_2(q) & 1 & 1 \\
             1^- & 18 & A_3 + 2A_1 & [\phi_1]^2 \times [\phi_1\phi_2\phi_4] & [\phi_2] & 
                    \Spin_{10}^-(q) & 1 & 1 \\
                 & 23 & D_5 & [\phi_1\phi_2\phi_8] & \\
                 & 25 & D_5(a_1) & [\phi_1\phi_2\phi_3\phi_4] & \\
             2^- & 24 & A_4 + A_1 & [\phi_1\phi_2\phi_{10}] & & \SU_5(q) \times \SL_2(q) & 1 &-1 \\ \hline
\overline{\text{\rm V}}.1^+ & 13 & A_2+2A_1 & [\phi_1\phi_2] \times [\phi_1\phi_2\phi_3] & 
                                [\phi_1] \times [\phi_1\phi_3] & \SL_2(q) \times \SL_2(q) & 1 & -1 \\
                        1^-  &    &         & [\phi_1 \phi_2] \times [\phi_1\phi_2\phi_6] & 
                                [\phi_2] \times [\phi_2\phi_6] & & -1 & 1 \\
                        2^+  & 21 & 2A_2+A_1 & [\phi_3] \times [\phi_1\phi_2\phi_3] & 
                                 [\phi_3] \times [\phi_1\phi_3] & \SL_2(q) & 1 &  1 \\
                        2^-  &    &         & [\phi_6] \times [\phi_1\phi_2\phi_6] & 
                                [\phi_6] \times [\phi_2\phi_6] & & -1  & -1 \\ \hline
\text{\rm VI.}1^+  & 25 & D_5(a_1) & [\phi_1\phi_2\phi_3\phi_4] & [\phi_1\phi_2\phi_3] & \SL_2(q^2) & 1 & 1 \\
  2^+   & 22 & A_5 & [\phi_1\phi_2\phi_3\phi_6] & [\phi_1\phi_3\phi_6] & \SL_2(q) & & \\
  1^-   & 25 & D_5(a_1) & [\phi_1\phi_2\phi_4\phi_6] & [\phi_1\phi_2\phi_6] & \SL_2(q^2) & -1 & 1 \\
  2^-   & 22 & A_5 & [\phi_1\phi_2\phi_3\phi_6] & [\phi_2\phi_3\phi_6] & \SL_2(q) & & -1 \\ \hline
\text{\rm VII.}1^+ & 30 & A_4+A_2 & [\phi_1\phi_3\phi_5] & [\phi_1\phi_3] & \SL_5(q) & -1 & -1 \\
               2^+  & 21 & A_5+A_1' & [\phi_2] \times [\phi_1\phi_2\phi_3\phi_6] 
                    & [\eta] \times [\phi_1\phi_3] & (\SL_2(q^3) \circ_{\eta} \SL_2(q)).\eta & & \\
               3^+  & 27 & A_3+A_2+A_1 & [\phi_2] \times [\phi_1\phi_2\phi_3\phi_4] 
                    & [\eta] \times [\phi_1\phi_3] & (\SL_4(q) \circ_{\eta} \SL_2(q)).\eta & & \\
               1^-  & 60 & E_7(a_3) & [\phi_2\phi_6\phi_{10}] & [\phi_2\phi_6] & \SU_5( q ) & 1 & 1 \\
               2^-  & 51 & A_5'' & [\phi_1] \times [\phi_1\phi_2\phi_3\phi_6] 
                    & [\eta] \times [\phi_2\phi_6] 
                    & (\SL_2( q^3 ) \circ_{\eta} \SL_2(q)).\eta & & \\
               3^-  & 57 & D_5(a_1) & [\phi_1] \times [\phi_1\phi_2\phi_4\phi_6] 
                    & [\eta] \times [\phi_2\phi_6] & (\SU_4(q) \circ_{\eta} \SL_2(q)).\eta & & -1
\\ \hline\hline
\end{array}
$$
\end{table}
}

\addtocounter{table}{-1}
{\footnotesize
\hspace*{-2.00cm}
\begin{table}[h]
\caption{Centralizers of defect groups (cont.)}
$$
\begin{array}{rrccccrr}\\ \hline\hline
\multicolumn{1}{c}{\text{\rm Case}} & n_{\bT} & c_{\bT} & T & Z(H) & H' &
\varepsilon_{\bL} & \varepsilon_{\bH} \\ \hline\hline
\text{\rm VIII.}1^+ & 17 & E_6(a_2) & [\phi_6] \times [\phi_1\phi_3\phi_6] & [\phi_1\phi_3] 
                    & {^3\!D}_4(q) & -1 & -1 \\
                    & 20 & A_5+A_1'' & [\phi_2] \times [\eta] \times [\phi_1\phi_2\phi_3\phi_6/\eta]  
                    &  & &  & \\ 
                    & 29 & E_6 & [\phi_1\phi_3\phi_{12}] &  & &  & \\ 
                2^+ & 25 & E_6(a_1) & [\phi_1\phi_9] & [3\phi_1] & \SL_3( q^3 ) & & \\ 
                1^- & 47 & A_5+A_2 & [\phi_3] \times [\phi_2\phi_3\phi_6] & [\phi_2\phi_6] 
                    & {^3\!D}_4(q) & 1 & 1 \\
                    & 50 & A_5' & [\phi_1] \times [\eta] \times [\phi_1\phi_2\phi_3\phi_6/\eta] & & & & \\
                    & 59 & E_7(a_2) & [\phi_2\phi_6\phi_{12}] & & & & \\
                2^- & 55 & E_7 & [\phi_2\phi_{18}] & [3\phi_2] & \SU_3( q^3 ) & & -1 \\ \hline
\text{\rm IX.}1^+ & 92 & A_7'' & [\phi_1\phi_2\phi_4\phi_8] & [\phi_1] & \SL_8(q) & 1 & 1 \\
              2^+ & 103 & A_6+A_1 & [\phi_1\phi_2\phi_7] & & \SL_7(q) \times \SL_2(q) & & \\
              3^+ & 107 & A_4+A_3 & [\phi_1\phi_2\phi_4\phi_5] & & \SL_5(q) \times \SL_4(q) & & \\
              1^- & 92 & A_7'' & [\phi_1\phi_2\phi_4\phi_8] & [\phi_2] & \SU_8( q ) &   &   \\
              2^- & 104 & E_7(a_1) & [\phi_1\phi_2\phi_{14}] & & \SU_7( q ) \times \SL_2(q) & & \\
              3^- & 108 & D_7(a_1) & [\phi_1\phi_2\phi_4\phi_{10}] & & \SU_5(q) \times \SU_4(q) & 
                  &   \\ \hline
\text{\rm X.}1^+ &  95 & A_3+A_2+2A_1 & [\phi_2]^2 \times [\phi_1\phi_2\phi_3\phi_4] 
                 & [\phi_1\phi_3] & \Spin_{10}^+(q) & 1 & 1 \\
                 &  99 & D_5(a_1)+A_2 & [\phi_1\phi_2\phi_3\phi_4\phi_6] & & & & \\
                 & 109 & D_5+A_2 & [\phi_1\phi_2\phi_3\phi_8] & & & & \\
             2^+ &  86 & E_6(a_2)+A_1 & [\phi_6] \times [\phi_1\phi_2\phi_3\phi_6] & 
                 & {^3\!D}_4(q) \times \SL_2( q ) & & \\
                 &  88 & A_5+2A_1 & [\phi_2]^2 \times [\phi_1\phi_2\phi_3\phi_6] & & & & \\
                 & 101 & E_6+A_1 & [\phi_1\phi_2\phi_3\phi_{12}] & & & & \\
             3^+ & 111 & A_4+A_2+A_1 & [\phi_1\phi_2\phi_3\phi_5] & & \SL_5(q) \times \SL_2(q) & & \\
             4^+ & 105 & E_6(a_1)+A_1 & [\phi_1\phi_2\phi_9] & [3\phi_1] 
                 & \SL_3( q^3 ) \times \SL_2( q ) & & \\
             1^- &  96 & D_5(a_1) & [\phi_1]^2 \times [\phi_1\phi_2\phi_4\phi_6] & [\phi_2\phi_6] 
                 & \Spin_{10}^-(q) & -1 & 1 \\
                 &  99 & D_5(a_1)+A_2 & [\phi_1\phi_2\phi_3\phi_4\phi_6] & & & & \\
                 & 110 & D_7(a_2) & [\phi_1\phi_2\phi_6\phi_8] & & & & \\
             2^- &  85 & A_5+A_2 & [\phi_3] \times [\phi_1\phi_2\phi_3\phi_6] & 
                 & {^3\!D}_4(q) \times \SL_2( q ) & & -1 \\
                 &  87 & A_5 & [\phi_1]^2 \times [\phi_1\phi_2\phi_3\phi_6] & & & & \\
                 & 102 & E_7(a_2) & [\phi_1\phi_2\phi_6\phi_{12}] & & & & \\
             3^- & 112 & E_7(a_3) & [\phi_1\phi_2\phi_6\phi_{10}] & & \SU_5(q) \times \SL_2(q) & & \\ 
             4^- & 106 & E_7 & [\phi_1\phi_2\phi_{18}] & [3\phi_2] & \SU_3( q^3 ) \times \SL_2( q ) 
                 & & 1 \\ \hline
\text{\rm XI.}1^+ & 107 & A_4+A_3 & [\phi_1\phi_2\phi_4\phi_5] & [\phi_1\phi_5] & \SL_4(q) & 1 & 1 \\
              2^+ & 111 & A_4+A_2+A_1 & [\phi_1\phi_2\phi_3\phi_5] & & \SL_3(q) \times \SL_2(q) & & \\
              1^- & 108 & D_7(a_1) & [\phi_1\phi_2\phi_4\phi_{10}] & [\phi_2\phi_{10}] & \SU_4(q) & & \\
              2^- & 112 & E_7(a_3) & [\phi_1\phi_2\phi_6\phi_{10}] & & \SU_3(q) \times \SL_2(q) & 
                  & \\ \hline\hline
\end{array}
$$
\end{table}
}

\addtocounter{table}{-1}
{\small
\hspace*{-2.00cm}
\begin{table}[h]
\caption{Centralizers of defect groups (cont.)}
$$
\begin{array}{rrccccrr}\\ \hline\hline
\multicolumn{1}{c}{\text{\rm Case}} & n_{\bT} & c_{\bT} & T & Z(H) & H' &
\varepsilon_{\bL} & \varepsilon_{\bH} \\ \hline\hline
\text{\rm XIII.}1^+ & 24 & A_4+A_1 & [\phi_1\phi_2\phi_5] & [\phi_1\phi_5]
                    & \SL_2(q) &  1 &  1 \\
                1^- & 24 & A_4+A_1 & [\phi_1\phi_2\phi_{10}] & [\phi_2\phi_{10}]
                    & & -1 & -1 \\ \hline
\text{\rm XIV.} 1^+ & 30 & A_4+A_2 & [\phi_1\phi_3\phi_5] & [\phi_1\phi_5] & \SL_3(q) & -1 & -1 \\
                1^- & 60 & E_7(a_3) & [\phi_2\phi_6\phi_{10}] & [\phi_2\phi_{10}] & \SU_3(q) & & \\ \hline
\text{\rm XV.}  1^+ & 22 & A_6 & [\phi_1\phi_7] & [\phi_1\phi_7] & \{ 1 \} & -1 & -1 \\
                1^- & 52 & E_7(a_1) & [\phi_2\phi_{14}] & [\phi_2\phi_{14}] & & &  1 \\ \hline
\text{\rm XVI.} 1^+ & 103 & A_6+A_1 & [\phi_1\phi_2\phi_7] & [\phi_1\phi_7] & \SL_2(q) & 1 & 1 \\
                1^- & 104 & E_7(a_1)& [\phi_1\phi_2\phi_{14}] & [\phi_2\phi_{14}] & & & -1 \\ \hline\hline
\end{array}
$$
\end{table}


\begin{thebibliography}{GHLMP96}

\bibitem[Alp86]{AlperinBook} J.~L. Alperin, \emph{Local Representation Theory}, 
	Cambridge Studies in Advanced Mathematics, vol.~11, Cambridge University 
	Press, Cambridge, 1986.

\bibitem[ADH18]{ADH18} J.~An, H.~Dietrich and S.-C.~Huang, \emph{Radical 
	$3$-subgroups of the finite groups of Lie type $E_6$}, J.~Pure 
	Appl.\ Algebra \textbf{222} (2018), 4040--4067.

\bibitem[AHL24]{AHL} J.~An, G.~Hiss and F.~L{\"u}beck, \emph{The inductive 
        blockwise Alperin weight condition for the Chevalley groups $F_4(q)$}, 
        Mem.\ Amer.\ Math.\ Soc.\ \textbf{304}, Number 1530, 2024. 
        DOI: https://doi.org/10.1090/memo/1530. 

\bibitem[BDR17]{BoDaRo} C.~Bonnaf{\'e}, J.-F.~Dat and R.~Rouquier, \emph{Derived
        categories and Deligne-Lusztig varieties II}, Ann.\ Math.\ \textbf{185} 
        (2017),  609--670.

\bibitem[BrMi89]{BrouMi} M.~Brou\'e and J.~Michel, \emph{Blocs et s\'eries de 
        Lusztig dans un groupe r\'eductif fini}, J.~Reine Angew.\ Math.\ 
        \textbf{395} (1989), 56--67.

\bibitem[Ca72]{Ca72} R.~W.~Carter, \emph{Conjugacy classes in the Weyl group},
         Compositio Math.\ \textbf{25} (1972), 1--59. 

\bibitem[Ca85]{C2} R.~W.~Carter, \emph{Finite Groups of Lie Type: Conjugacy 
        Classes and Complex Characters}, John Wiley \& Sons, Inc., New York, 
        1985.

\bibitem[DeMi87]{DeMi} D.~I.~Deriziotis and G.~O.~Michler, \emph{Character table 
        and blocks of finite simple triality groups ${^3\!D}_4(q)$}, Trans.\ 
        Amer.\ Math.\ Soc.\ \textbf{303} (1987), 39--70. 

\bibitem[DiMi20]{DiMi2} F.~Digne and J.~Michel, \emph{Representations of 
        Finite Groups of Lie Type}, London Math.\ Soc.\
        Students Texts 95, Cambridge University Press, Second Edition, 2020.

\bibitem[DuMa25]{DuMa25} O.~Dudas and G.~Malle, \emph{Decomposition matrices for 
        groups of Lie type in non-defining characteristic}, Mem.\ Amer.\ Math.\ 
        Soc.\ \textbf{310} (2025), no.\ 1569. 

\bibitem[Du04]{Du04} O.~D{\"u}vel, \emph{On Donovan's conjecture}, J.~Algebra 
	\textbf{272} (2004), 1--26. 

\bibitem[En00]{En00} M.~Enguehard, \emph{Sur les $l$-blocs unipotents des 
        groupes r\'eductifs finis quand~$l$ est mauvais}, J.~Algebra {\bf 230} 
        (2000), 334--377.

\bibitem[Ge91]{Ge91} M.~Geck, \emph{Generalized Gel'fand-Graev characters for 
        Steinberg's triality groups and their applications}, Comm.\ Algebra 
        \textbf{19} (1991), 3249--3269. 

\bibitem[GHLMP96]{chevie} {M.~Geck, G.~Hiss, F.~L\"ubeck, G.~Malle, and 
        G.~Pfeiffer}, \emph{{\sf CHEVIE}---A system for computing and processing 
        generic character tables}, AAECC \textbf{7} (1996), 175--210.

\bibitem[GeMa20]{GeMa} M.~Geck and G.~Malle, \emph{The Character Theory of 
        Finite Groups of Lie Type, A Guided Tour}, Cambridge Studies in Advanced
        Mathematics, 187, Cambridge University Press, Cambridge, 2020.

\bibitem[GLS98]{Gor} D.\ Gorenstein, R.\ Lyons and R.\ Solomon, \emph{The 
	Classification of Finite Simple Groups, Number 3}, Mathematical 
	Surveys and Monographs, AMS, Providence, 1998.

\bibitem[HL20]{HL20} G.~Hiss and C.~Lassueur, \emph{The classification of the 
	trivial source modules in blocks with cyclic defect groups}, Algebr.\ 
	Represent.\ Theory \textbf{24} (2021), no. 3, 673--698.

\bibitem[HL24]{HL24} G.~Hiss and C.~Lassueur, \emph{On the source algebra 
        equivalence class of blocks with cyclic defect groups, I}, 
        Beitr.\ Algebra\ Geom.\ \textbf{65} (2024), 187--207.

\bibitem[HL25]{HL25} G.~Hiss and C.~Lassueur, \emph{On the source algebra 
        equivalence class of blocks with cyclic defect groups, II}, preprint,
        \url{https://doi.org/10.48550/arXiv.2502.09176}.

\bibitem[HL26]{HL26} G.~Hiss and C.~Lassueur, \emph{On the source algebra 
        equivalence class of blocks with cyclic defect groups, III}, preprint,
        \url{https://doi.org/10.48550/arXiv.2601.01582}.

\bibitem[KeMa13]{KeMa13} R.~Kessar and G.~Malle, \emph{Quasi-isolated blocks and 
                 Brauer's height zero conjecture}, Ann.\ of Math.\ (2)
                 {\bf 178} (2013), 321--384.

\bibitem[Lue21]{LL0} F.~L{\"u}beck, \emph{Data for Finite Groups of Lie Type 
        and Related Algebraic Groups},
        \url{http://www.math.rwth-aachen.de/~Frank.Luebeck/chev/}.

\bibitem[Lue21a]{LL2} F.~L{\"u}beck, \emph{Character Degrees and their 
        Multiplicities for some Groups of Lie Type of Rank $< 9$},
	\url{http://www.math.rwth-aachen.de/~Frank.Luebeck/chev/DegMult/index.html}.

\bibitem[Lue21b]{LL3} F.~L{\"u}beck, \emph{Elements of order $2$ and $3$ in 
        Exceptional Groups of Lie Type},
        \url{http://www.math.rwth-aachen.de/~Frank.Luebeck/chev/23elts.html}.

\bibitem[Lue21c]{LL} F.~L{\"u}beck, \emph{Centralizers and numbers of semisimple
        classes in exceptional groups of Lie type},
        \url{http://www.math.rwth-aachen.de/~Frank.Luebeck/chev/CentSSClasses/}.

\bibitem[Lue23]{LL4} F.~L{\"u}beck, \emph{Structure of maximal tori in 
        exceptional groups},
        \url{http://www.math.rwth-aachen.de/~Frank.Luebeck/chev/maxtorexc.html}.

\bibitem[Lu23a]{LL4a} F.~L{\"u}beck, \emph{Greatest common divisors of values 
        of integer polynomials and an application to maximal tori},
        \url{arXiv:2308.10971}.

\bibitem[Lu88]{Lu} G.~Lusztig, \emph{On the representations of reductive groups 
        with disconnected centre}, Ast\'erisque \textbf{168} (1988), 157--166.

\bibitem[LuSr77]{LuSr77} G.~Lusztig and B.~Srinivasan, \emph{The characters of 
        the finite unitary groups}, J.~Algebra \textbf{49} (1977), 167--171. 

\bibitem[Ma14]{MalleAb} G.~Malle, \emph{On the inductive Alperin-McKay and 
        Alperin weight conjecture for groups with abelian Sylow subgroups},
        J.~Algebra \textbf{397} (2014), 190--208.

\bibitem[MaTe11]{MaTe} G.~Malle and D.~Testerman, \emph{Linear Algebraic Groups 
        and Finite Groups of Lie Type}, Cambridge University Press, Cambridge, 
        2011.

\bibitem[Mi15]{Michel} J.~Michel, \emph{The development version of the 
        {\tt CHEVIE} package of {\tt GAP3}}, J.~Algebra \textbf{435} (2015),
        308--336.

\bibitem[Spa82]{Spa82} N.~Spaltenstein, \emph{Caract{\`e}res unipotents de 
        ${^3\!D}_4(\mathbb{F}_q)$}, Comment.\ Math.\ Helv.\ \textbf{57} (1982), 
        676--691.

\end{thebibliography}
\end{document}